\documentclass{amsart}

\input xypic 
\input xy 
\xyoption{all} 
\usepackage{amssymb}
\usepackage{microtype} 

\usepackage{tikz-cd}

\usepackage{float}
\usepackage{graphicx}
\usepackage{xcolor}
\usepackage{accents}

\usepackage[bookmarksnumbered, bookmarksopen, 
colorlinks,citecolor=blue,linkcolor=blue,backref]{hyperref}

\newtheorem{theorem}{Theorem}[section]
\newtheorem{proposition}[theorem]{Proposition}
\newtheorem{lemma}[theorem]{Lemma}
\newtheorem{corollary}[theorem]{Corollary}

\theoremstyle{definition}

\newtheorem{remark}[theorem]{Remark}

\newcommand{\qqed}{\hfill\Box}
\newcommand{\Z}{\mathbb Z}
\newcommand{\Q}{\mathbb Q}
\newcommand{\R}{\mathbb R}
\newcommand{\C}{\mathbb C}

\newcommand{\Spinc}{\operatorname{Spin}^{c}}
\newcommand{\ch}{\operatorname{ch}}
\newcommand{\ind}{\operatorname{ind}}
\newcommand{\tors}{\operatorname{tors}}
\newcommand{\Sq}{\operatorname{Sq}}
\newcommand{\Ahat}{\widehat A}
\newcommand{\Lclass}{\mathcal L}

\makeatletter
\@ifundefined{subjclassname@2020}{\@namedef{subjclassname@2020}{2020 Mathematics Subject Classification}}{}
\makeatother
\hypersetup{pdfauthor={Fei Han, Ruizhi Huang, Weiping Zhang},pdftitle={Wu classes, signatures and Dirac indices on spin$^c$ manifolds}}

\begin{document}

\title[Wu classes, signatures and Dirac indices]
{Wu classes, signatures and Dirac indices on spin$^c$ manifolds}

\author{Fei Han}
\address{Department of Mathematics,
National University of Singapore, Singapore 119076}
\email{mathanf@nus.edu.sg}

\author{Ruizhi Huang} 
\address{State Key Laboratory of Mathematical Sciences \& Institute of Mathematics, Academy of Mathematics and Systems Science, Chinese Academy of Sciences, Beijing 100190, China
	\newline
	\indent School of Mathematical Sciences, University of Chinese Academy of Sciences, Beijing 100049, China} 
\email{huangrz@amss.ac.cn} 
   \urladdr{https://sites.google.com/site/hrzsea/}

\author{Weiping Zhang}
\address{Weiping Zhang, Chern Institute of Mathematics \& LPMC, Nankai
University, Tianjin 300071, China.}
\email{weiping@nankai.edu.cn}

\date{}
\subjclass[2020]{Primary 57R20, 58J20; Secondary 55N22, 57R77}
\keywords{spin$^c$ manifold, integral tangential Wu class, modified signature, twisted Dirac index}

\begin{abstract}
Let $\mu$ be an integral lift of the middle-dimensional tangential
Wu class of a closed spin$^c$ $4n$-manifold $M$.
Motivated by the work of Hopkins and Singer on quadratic refinements,
we realize the integer
\[
    \frac{\sigma_\mu(M)}8
    =\frac{\sigma(M)-\langle\mu^2,[M]\rangle}{8}
\]
as the index of a twisted spin$^c$ Dirac operator.

For a universal integral Wu lift, the twisting class
is given by a polynomial with integer coefficients in the
determinant line bundle and the exterior powers of the
complexified tangent bundle.
We construct this polynomial by solving a finite system
of linear congruences.

Moreover, using the stable Adams--Chern characters, we construct
a natural quadratic operation in complex $K$-theory and extend
the classical Todd--Wu formula of Atiyah and Hirzebruch to
spin$^c$ bundles.
Combining these two constructions, we show an
index-theoretic interpretation of the quadratic refinement
associated with variations of the Wu lift by twice an
arbitrary middle-dimensional integral cohomology class.
This also yields an index formula for $\sigma_\mu(M)/8$
without assuming that $\mu$ is universal.
\end{abstract}

\maketitle
\setcounter{tocdepth}{2}
\tableofcontents

\section{Introduction}
\label{sec:intro}
Let $M$ be a closed smooth oriented manifold of dimension $4n$.
The middle-dimensional tangential Wu class
$v_{2n}(TM)\in H^{2n}(M;\Z/2)$ satisfies the identity
\cite[Section~11]{MS74}
\[
    \langle z^2,\rho_2([M])\rangle
    =\langle z\,v_{2n}(TM),\rho_2([M])\rangle,
    \qquad z\in H^{2n}(M;\Z/2),
\]
where $[M]\in H_{4n}(M;\Z)$ is the fundamental class and
$\rho_2$ denotes reduction modulo $2$. 
An integral lift $\mu\in H^{2n}(M;\Z)$ of $v_{2n}(TM)$
is therefore a characteristic element of the unimodular
intersection form on $H^{2n}(M;\Z)/\tors$.
By the classical theory of symmetric bilinear forms
\cite{MH73}, we have
\begin{equation}\label{eq:integrality-intro}
    \langle\mu^2,[M]\rangle\equiv\sigma(M)\pmod8,
\end{equation}
where $\sigma(M)$ is the signature of $M$.
Following the terminology of Han and Huang
\cite[Section~1.3]{HH22}, we call
\[
    \sigma_\mu(M)=\sigma(M)-\langle\mu^2,[M]\rangle
\]
the \emph{modified signature} associated with the integral
Wu class $\mu$.
The congruence~\eqref{eq:integrality-intro} shows that
$\sigma_\mu(M)/8$ is an integer.

Hopkins and Singer relate this integer to quadratic
refinements of intersection pairings.
In dimension $4$, when $\mu$ is the first Chern class
of the determinant line bundle of a spin$^c$ structure,
$\sigma_\mu(M)/8$ is the negative of the corresponding
Dirac index.
Its variation under changes of the spin$^c$ structure
gives a quadratic refinement of the intersection
pairing~\cite[(1.1)--(1.2)]{HS05}.
In higher dimensions, they develop a theory of quadratic
refinements associated with integral Wu structures,
including a refinement in differential cohomology for
families of manifolds.
In particular, they remark that a spin$^c$ structure on
a $4n$-manifold determines an integral Wu structure for
which the associated integer $-\sigma_\mu(M)/8$ is the
index of an operator.
They also point out the difficulty of understanding
analytically the variation of this invariant under
arbitrary changes of the integral Wu lift
\cite[pp.~331--332]{HS05}.

In view of the work of Hopkins and Singer~\cite{HS05},
it is natural to ask whether the modified signature and
its variation under changes of the integral Wu lift admit
explicit twisted Dirac index formulas.
In this paper, we provide an affirmative answer
to this question.

For a fixed universal integral Wu lift, the twisting class
is given by a polynomial with integer coefficients in the
exterior powers of the complexified tangent bundle and the
determinant line bundle.
For an arbitrary integral Wu lift on a fixed manifold, we
realize the associated quadratic refinement as a twisted
Dirac index by constructing a natural quadratic operation
from middle-dimensional integral cohomology to complex
$K$-theory.
Combining these two results, we obtain a twisted Dirac
index formula for the modified signature associated with
any integral Wu lift, not necessarily a universal one.

$\, $

We first consider an index-theoretic interpretation of the
modified signature associated with a universal integral Wu lift.
Let $M$ be a closed smooth spin$^c$ manifold. 
On the one hand, the Wu classes on the classifying space
$B\Spinc$ for stable spin$^c$ vector bundles admit integral
lifts~\cite[Section~2]{HHZ26}.
On the other hand, a spin$^c$ structure gives rise to
the spin$^c$ Dirac operator $D_M^c$. 
Let $L$ be the determinant line bundle associated to the
spin$^c$-manifold $M$, such that the Chern class
$c_1(L)\equiv\omega_2(TM)\pmod 2$, where $\omega_2(TM)$ is
the second Stiefel-Whitney class of $M$.
For convenience, we write $c=c_1(L)$ and
$T_\C M=TM\otimes_\R\C$.
By the Atiyah-Singer index theorem~\cite{AS68,LM89}, we have
\begin{equation}\label{eq:index-intro}
    \ind(D_M^c\otimes E)
    =\langle e^{c/2}\Ahat(TM)\ch(E),[M]\rangle
\end{equation}
for any virtual complex vector bundle $E$ over $M$,
where $\Ahat(TM)$ is the total $\widehat A$-class and
$\ch(E)$ is the Chern character (cf.~\cite[Section~1.4]{ZF22}).

The following theorem realizes the integer $\sigma_\mu(M)/8$
as the index of the spin$^c$ Dirac operator coupled to
a virtual bundle constructed from $TM$ and $L$. 
We use the same notation for a universal characteristic
class and its pullback along the classifying map of the
corresponding bundle.

\begin{theorem}\label{thm:main}
Fix $n\geq1$ and a universal integral lift
$\mu\in H^{2n}(B\Spinc;\Z)$ of the tangential Wu class $v_{2n}$.
There is a polynomial with integer coefficients in $L$
and the exterior powers of $T_\C M$ defining a virtual
bundle $\Theta_n(TM,L)$ on every closed spin$^c$
$4n$-manifold $M$ such that
\[
    \frac{\sigma_\mu(M)}8
    =\ind(D_M^c\otimes\Theta_n(TM,L)).
\]
The polynomial can be chosen to depend only on $n$ and
the rational image of $\mu$, and can be explicitly
constructed by a finite procedure based on solving
a system of linear congruences.
\end{theorem}

Theorem~\ref{thm:main} provides an explicit index realization
of the invariant discussed by Hopkins and Singer
\cite[p.~332]{HS05}.
It applies to any universal integral lift of the tangential
Wu class, including those constructed by Han, Huang and Zhang
\cite[Section~2]{HHZ26} following the
approach of Hopkins and Singer~\cite[Appendix~E.1]{HS05}. 
As we shall see in the sequel, the index realization of the modified
signature extends to arbitrary integral Wu lifts, not
necessarily arising from universal characteristic classes.

To establish the existence of the twisting class in
Theorem~\ref{thm:main}, we apply the spin$^c$
Hattori--Stong theorem in Gilkey's divisibility
form~\cite[Theorem~1.1(b)]{Gil88} in
Section~\ref{sec:existence}.
To make the construction explicit, we use the complexified
$KO$-Pontryagin classes to obtain twists with prescribed
leading terms in their Chern characters in
Section~\ref{subsec:KOpclass}, and establish a reduction
formula for twists by powers of the determinant line
bundle in Section~\ref{subsec:line}.
Combining these results, we reduce the construction of
the twisting class to solving a finite system of linear
congruences in Section~\ref{subsec:finite};
see Theorem~\ref{thm:finite}.

To illustrate Theorem~\ref{thm:main}, consider the tangential
integral spin$^c$ Wu classes of Han--Huang--Zhang
\cite[Example~2.1]{HHZ26}. 
Writing $\mu_{2n}$ for the lift in degree $2n$, the first
three lifts are given in rational cohomology by
\[\label{eq:small-lifts-intro}
    \mu_2=-c,\qquad
    \mu_4=\frac{p_1+c^2}{2},\qquad
    \mu_6=\frac{c^3-cp_1}{2},
\]
where $p_j=p_j(TM)$ is the $j$-th Pontryagin class.
The corresponding twisting classes can be chosen as follows:
\[
 \begin{array}{c|l}
    \dim M&\Theta_n(TM,L)\\ \hline
    4&-1\\
    8&-35+8L-L^2\\
    12&T_\C M+42-55L+10L^2-L^3.
 \end{array}
\]
These index formulas can be verified directly from the Atiyah-Singer
index theorem and the Hirzebruch signature theorem.
In dimension $4$, the formula is simply the spin$^c$ 
index formula, as noted by Hopkins and Singer~\cite[(1.2)]{HS05}.

$\, $

We now turn to an index-theoretic interpretation of the
variation of the modified signature with respect to the
integral Wu lift.
Let $M$ be a closed smooth spin$^c$ manifold of dimension
$4n$, and let $\mu\in H^{2n}(M;\Z)$ be any integral lift
of the tangential Wu class $v_{2n}(TM)$.
Set
\[
 \begin{split}
    q_\mu(x)
    &=\frac12\langle x^2-\mu x,[M]\rangle\\
    &=\frac{\sigma_\mu(M)-\sigma_{\mu-2x}(M)}8,
    \qquad x\in H^{2n}(M;\Z).
 \end{split}
\]
The congruence~\eqref{eq:integrality-intro} shows that
$q_\mu(x)\in\Z$, and
\[
    q_\mu(x+y)-q_\mu(x)-q_\mu(y)=\langle xy,[M]\rangle.
\]
This is the numerical quadratic refinement of the
middle-dimensional intersection pairing considered by
Hopkins and Singer~\cite{HS05}.

To realize this quadratic refinement as a Dirac index,
we use the $n$-th Todd number
\[\label{eq:todd-denominator}
    T_n=\prod_{p\ \mathrm{prime}}p^{\lfloor n/(p-1)\rfloor},
    \qquad n\geq1.
\]

We write $K^0$ and $\widetilde K^0$ for complex $K$-theory
and reduced complex $K$-theory, respectively. 
For an integral homology or cohomology class $\alpha$,
we write $\alpha_\Q$ for its rational image, omitting
the subscript in rational characteristic class formulas
when no confusion can arise.
For a class $\alpha$ with components in several degrees,
we write $[\alpha]_i$ for its component in degree $i$.

\begin{theorem}\label{thm:variation}
Let $V$ be the universal stable spin$^c$ bundle over
$B\Spinc$ with determinant class $c$.
For each $n\geq1$, there exist a universal integral lift
$\mu^{\mathrm{Td}}\in H^{2n}(B\Spinc;\Z)$ of the
tangential Wu class $v_{2n}(V)$ and a natural quadratic
operation
\[
    B_n\colon H^{2n}(Y;\Z)\longrightarrow\widetilde K^0(Y),
\]
defined for finite CW complexes $Y$ of dimension at
most $4n$, satisfying
\[
    (\mu^{\mathrm{Td}})_\Q=T_n[e^{c/2}\Ahat(V)]_{2n},
    \qquad
    \ch(B_n(z))=\frac{T_nz+z^2}{2}
\]
for $z\in H^{2n}(Y;\Z)$.

On every closed spin$^c$ $4n$-manifold $M$, we have
\[
    q_{\mu^{\mathrm{Td}}}(x)
    =\ind(D_M^c\otimes B_n(-x)),
    \qquad x\in H^{2n}(M;\Z).
\]

More generally, let $\mu\in H^{2n}(M;\Z)$ be any
integral lift of $v_{2n}(TM)$, and write
$\mu=\mu^{\mathrm{Td}}+2a$ with $a\in H^{2n}(M;\Z)$.
Then
\[\label{eq:variation-index}
    q_\mu(x)
    =\ind\bigl(D_M^c\otimes[B_n(a-x)-B_n(a)]\bigr),
    \qquad x\in H^{2n}(M;\Z).
\]
For a fixed operation $B_n$, the twisting class
$B_n(a-x)-B_n(a)$ in $\widetilde K^0(M)$ is independent
of the choices of $\mu^{\mathrm{Td}}$ and $a$.
\end{theorem}

Theorem~\ref{thm:variation} resolves the problem posed by
Hopkins and Singer~\cite[p.~332]{HS05} for numerical
quadratic refinements.
For a fixed spin$^c$ structure and integral Wu lift $\mu$,
it realizes $q_\mu(x)$ as the index of the Dirac operator
coupled to a virtual bundle constructed from $x$.

Combining Theorems~\ref{thm:main} and~\ref{thm:variation},
we further obtain an index formula for the modified signature
associated with an arbitrary integral Wu lift
$\mu=\mu^{\mathrm{Td}}+2a$ on $M$:
\[
    \frac{\sigma_\mu(M)}8
    =\ind\bigl(D_M^c\otimes[\Theta_n^{\mathrm{Td}}(TM,L)-B_n(a)]\bigr),
\]
where $\Theta_n^{\mathrm{Td}}(TM,L)$ is a twisting class provided
by Theorem~\ref{thm:main} for the universal lift
$\mu^{\mathrm{Td}}$; see Corollary~\ref{cor:arbitrary-lift-index}.
Thus the index realization of the modified signature extends
to integral Wu lifts that need not arise from universal
characteristic classes.

The Todd number $T_n$, which appears in both constructions
in Theorem~\ref{thm:variation}, is the least common
denominator of the coefficients of the $n$-th Todd
polynomial~\cite[Section~3.7, Lemma and (19)]{AH61}.
Adams's integral Chern character theorem~\cite{Ad61}
plays a central role in both constructions.
In Section~\ref{subsec:B-operation}, we construct the
operation $B_n$ and establish its quadraticity in integral
$K$-theory.
In Section~\ref{subsec:toddwu}, we apply the stable
Adams-Chern characters to the $K$-theory Thom orientation
to construct the universal integral Wu lift $\mu^{\mathrm{Td}}$.
This construction extends the classical Todd--Wu formula
of Atiyah and Hirzebruch~\cite[Section~2.11, (18)]{AH61}
to the spin$^c$ setting; see Lemma~\ref{lem:todd-wu-lift}
and Remark~\ref{rem:todd-wu}.
We then use the quadraticity of $B_n$ to establish the
index formula for arbitrary integral Wu lifts.

In dimension $4$, $\mu^{\mathrm{Td}}=c$.
For $x\in H^2(M;\Z)$, let $L_x$ be the complex line
bundle with $c_1(L_x)=x$.
Since $T_1=2$, one may take $B_1(-x)=L_x^{-1}-1$,
and Theorem~\ref{thm:variation} implies
\[
    q_c(x)=\ind(D_M^c\otimes L_x^{-1})-\ind(D_M^c).
\]
This recovers the index formula of Hopkins and
Singer~\cite[(1.1)--(1.2)]{HS05}.

In dimension $8$, we use a $27$-dimensional irreducible
complex representation of $E_6$ for an analogous construction.
For $x\in H^4(M;\Z)$, let $W(x)$ be the complex vector
bundle associated with the principal $E_6$-bundle classified
by $x$. With a suitable choice of generator of
$H^4(BE_6;\Z)$, we have
\[
    \ch(W(x))=27+6x+\frac{x^2}{2}.
\]
Since $T_2=12$, we may take $B_2(-x)=W(-x)-27$, and 
Theorem~\ref{thm:variation} implies 
\[
    q_{\mu^{\mathrm{Td}}}(x)
    =\ind(D_M^c\otimes W(-x))-27\ind(D_M^c).
\]
This construction is motivated by the discussion of the
spin$^c$ case in~\cite[Section~4.4]{HTY22} and related
constructions using $E_8$-bundles in~\cite{FH21,HHLZ22};
see Appendix~\ref{subsec:variation-examples} for details.

$\, $

The index-theoretic interpretation of characteristic numbers
has been studied extensively from various perspectives.
Among the results closely related to ours are the
cancellation formulas obtained through modular invariance
by Liu and Han--Zhang~\cite{Liu95,HZ04}, which give rise
to various divisibility and congruence formulas involving
the signature.
In the higher-dimensional Rokhlin-type formulas studied
by Han and Zhang, the signature correction arises from
the self-intersection of a characteristic submanifold,
rather than the square of a middle-dimensional integral
Wu lift.

More closely related to Theorem~\ref{thm:variation},
Han--Huang--Liu--Zhang~\cite[Section~2.2]{HHLZ22}
use modular invariance and $E_8$ bundles to relate cubic
forms on degree-$4$ integral cohomology to twisted Dirac
indices on $12$-dimensional spin$^c$ manifolds.
In contrast, our formulas concern quadratic refinements 
of the middle-dimensional intersection pairing and hold in 
all dimensions $4n$.

$\, $

The paper is organized as follows.
In Sections~\ref{sec:existence} and~\ref{sec:finite},
we establish the existence and show a finite construction
of the twisting class in Theorem~\ref{thm:main}.
In Section~\ref{sec:external}, we prove
Theorem~\ref{thm:variation}.
In Appendix~\ref{subsec:variation-examples}, we
describe low-dimensional models for the variation
of the Wu lift.

\bigskip

\noindent{\bf Acknowledgements.}
Fei Han was partially supported by the grant AcRF A-8000451-00-00 from National University of Singapore. Ruizhi Huang was supported in part by the National Natural Science Foundation of China (Grant nos. 12331003 and 12288201) and the National Key R\&D Program of China (No. 2021YFA1002300). Weiping Zhang was partially supported by NSFC Grant No. 11931007, National Key R\&D Program of China (2024YFA1013202) and Nankai Zhide Foundation.

\bigskip

\noindent{\bf Use of artificial intelligence.}
The authors used generative AI tools to assist in developing
mathematical results and proofs and in drafting the manuscript.
The authors have carefully examined the results, verified
every mathematical argument, and thoroughly revised the
entire manuscript. They take full responsibility for its
content and final form.

\section{Integral characteristic numbers and index realization}
\label{sec:existence}
In this section, we prove the existence part of Theorem~\ref{thm:main} as a consequence of the spin$^c$ Hattori--Stong theorem. 
Let $M$ be a closed smooth spin$^c$ manifold of dimension $4n$. 
Fix a universal integral lift $\mu\in H^{2n}(B\Spinc;\Z)$ of the
tangential Wu class $v_{2n}$ as in Theorem~\ref{thm:main}. Since the rational cohomology ring of $B\Spinc$ is given by
\begin{equation}\label{eq:rational-cohomology}
    H^*(B\Spinc;\Q)\cong \Q[c,p_1,p_2,\ldots],
    \qquad |c|=2,\quad |p_j|=4j,
\end{equation}
the rational image of $\mu$ can be expressed as a homogeneous
polynomial in $c,p_1,p_2,\ldots$ with rational coefficients. Therefore, by \eqref{eq:integrality-intro} the modified signature
\[
\sigma_\mu(M)/8=\frac{\sigma(M)-\langle\mu^2,[M]\rangle}{8}
\]
is an integral bordism invariant.

Let $\Omega_d^{\Spinc}$ denote the bordism group of closed
smooth $d$-dimensional manifolds equipped with stable
spin$^c$ structures.
The following lemma is immediate.

\begin{lemma}\label{lemma:bordism-functional}
The assignment $M\mapsto\sigma_\mu(M)/8$ defines an element of
\[
    \operatorname{Hom}(\Omega_{4n}^{\Spinc}/\tors,\Z),
\]
the integral dual of the torsion-free quotient of the
spin$^c$ bordism group. $\qqed$
\end{lemma}

Given a spin$^c$ structure on $M$, let $L$ denote its determinant
line bundle. Following~\cite{Gil88}, we consider the subring
\begin{equation}\label{eq:LambdaTML}
   \Lambda(TM,L)=\Z[L,\Lambda^1(T_\C M),\Lambda^2(T_\C M),\ldots]
    \subseteq K^0(M)
\end{equation}
generated by $L$ and the exterior powers of the complexified
tangent bundle $T_\C M=TM\otimes_{\R}\C$.
We shall use the following form of the spin$^c$ Hattori--Stong theorem.

\begin{theorem}[{Spin$^c$ Hattori--Stong, \cite[Theorem~1.1(b)]{Gil88}}]\label{thm:HS}
Let $m\geq1$ and $[M]\in\Omega_{2d}^{\Spinc}$. If
\[
 \ind(D_M^c\otimes E)\equiv0\pmod m
\]
for every $E\in \Lambda(TM, L)$, then
\[
 [M]\in m\Omega_{2d}^{\Spinc}+\tors(\Omega_{2d}^{\Spinc}),
\]
where $\tors(-)$ denotes the torsion subgroup. ~$\qqed$
\end{theorem}
 
We first prove an elementary lattice lemma.
\begin{lemma}\label{lem:dual-lattice}
Let $A$ be a finitely generated free abelian group and let $S\subseteq\operatorname{Hom}(A,\Z)$ be a subgroup. Suppose that for every prime $p$ and every $a\in A$,
\[
 \bigl(s(a)\equiv0\pmod p\text{ for all }s\in S\bigr)
 \quad\Longrightarrow\quad a\in pA.
\]
Then $S=\operatorname{Hom}(A,\Z)$.
\end{lemma}
\begin{proof}
If $A=0$, there is nothing to prove. Otherwise the hypothesis implies $S\ne0$. By the Smith normal form theorem, there exist bases
$a_1,\ldots,a_r$ of $A$ and $s_1,\ldots,s_k$ of $S$ such that
\[
 \bigl(s_i(a_j)\bigr)_{
       \substack{1\leq i\leq k\\1\leq j\leq r}}
 =\left(\begin{array}{cccc|ccc}
 d_1&0&\cdots&0&0&\cdots&0\\
 0&d_2&\cdots&0&0&\cdots&0\\
 \vdots&\vdots&\ddots&\vdots&\vdots&&\vdots\\
 0&0&\cdots&d_k&0&\cdots&0
 \end{array}\right),
\]
where $0<d_1\mid d_2\mid\cdots\mid d_k$. 

If $k<r$, let $a=a_{k+1}$. Then $s(a)=0$ for every $s\in S$, whereas $a\notin pA$ for every prime $p$. This contradicts the hypothesis, so $k=r$.

If some $d_i>1$, choose a prime $p\mid d_i$ and let $a=a_i$. For every generator $s_j$ one has $s_j(a)=\delta_{ij}d_i\equiv0\pmod p$, hence the same is true for every $s\in S$. But $a_i\notin pA$, again a contradiction. Thus $d_1=\cdots=d_r=1$, so the matrix $\bigl(s_i(a_j)\bigr)$ is the identity matrix and $s_1,\ldots,s_r$ is a dual basis of $a_1,\ldots,a_r$.
\end{proof}

\begin{proposition}\label{prop:all-functional}
Every homomorphism $\Omega_{4n}^{\Spinc}/\tors\longrightarrow\Z$ can be realized as the index homomorphism of a spin$^c$ Dirac operator twisted by a polynomial in $\Lambda(TM,L)$.
\end{proposition}
\begin{proof}
Set $A=\Omega_{4n}^{\Spinc}/\tors$, and let $S$ be the subgroup
of $\operatorname{Hom}(A,\Z)$ generated by the index homomorphisms
of spin$^c$ Dirac operators twisted by classes in $\Lambda(TM,L)$.
These homomorphisms are well defined by the spin$^c$ Atiyah--Singer
index theorem and the fact that every homomorphism to $\Z$
vanishes on torsion.
Applying Theorem~\ref{thm:HS} with $m=p$ for each prime $p$,
we obtain
\[
    \bigl(s(a)\equiv0\pmod p\text{ for all }s\in S\bigr)
    \quad\Longrightarrow\quad a\in pA.
\]
Hence, Lemma~\ref{lem:dual-lattice} implies that
$S=\operatorname{Hom}(A,\Z)$.
Since the index is additive in the twisting class and
$\Lambda(TM,L)$ is closed under integral linear combinations,
the proposition follows.
\end{proof}

We can now prove the existence part of Theorem~\ref{thm:main}.

\begin{proof}[Proof of the existence part of Theorem~\ref{thm:main}]
This follows directly from Lemma \ref{lemma:bordism-functional} and Proposition~\ref{prop:all-functional}. 	
\end{proof}
 
To conclude this section, we establish two auxiliary
lemmas for use in the subsequent sections.
The first concerns stable inversion on $B\Spinc$,
which will also play a role in Section~\ref{sec:external}.

\begin{lemma}\label{lem:stable-inversion}
Let $V$ be the universal stable spin$^c$ bundle over
$B\Spinc$ with determinant class $c$.
There exists a homotopy equivalence
\[
    \iota\colon B\Spinc\longrightarrow B\Spinc
\]
such that
\[
    \iota^*(V)=-V,
    \qquad
    \iota\circ\iota\simeq\mathrm{id}.
\]
Moreover, we have
\[
    \iota^*(c)=-c,\qquad
    \iota^*(p(V))=p(V)^{-1},\qquad
    \iota^*(\Ahat(V))=\Ahat(V)^{-1},
\]
where the first identity holds in integral cohomology
and the latter two in rational cohomology.
\end{lemma}

\begin{proof}
Recall that $B\Spinc$ is an infinite loop space with
multiplication induced by Whitney sum
\cite[Section~1.2.2]{DY23}.
Let $\iota\colon B\Spinc\to B\Spinc$ be the homotopy
inverse of the identity map with respect to this
multiplication $m$, so that the composite
\[
    B\Spinc\xrightarrow{(\mathrm{id},\iota)}
    B\Spinc\times B\Spinc\xrightarrow{m}B\Spinc
\]
is null-homotopic. 
Thus
\[
    V\oplus\iota^*(V)=0
\]
as stable spin$^c$ bundles, which implies 
$\iota^*(V)=-V$ and
$\iota\circ\iota\simeq\mathrm{id}$.
In particular, $\iota$ is a homotopy equivalence.

Since the determinant line bundle of a Whitney sum
is the tensor product of the determinant line bundles
\cite[Section~2.2]{PV17}, the determinant class is
additive under Whitney sum. Hence
\[
    c+\iota^*(c)=0.
\]
Similarly, by the multiplicativity of the total
Pontryagin class in rational cohomology and of the
$\widehat A$-class, we have
\[
    p(V)\,\iota^*(p(V))=1,
    \qquad
    \Ahat(V)\,\iota^*(\Ahat(V))=1.
\]
These show the remaining identities in the lemma. 
\end{proof}

Using stable inversion, we now show that rational
characteristic polynomials are determined by their
characteristic numbers on closed spin$^c$ manifolds.

\begin{lemma}\label{lem:rational-detection}
Let $P\in\Q[c,p_1,p_2,\ldots]$ be homogeneous of cohomological
degree $4n$. If
\[
    \langle P(c,p_1,p_2,\ldots),[M]\rangle=0
\]
for every closed spin$^c$ $4n$-manifold $M$, then $P=0$.
\end{lemma}

\begin{proof}
By the rational stable Hurewicz theorem
\cite[Proposition~78.1]{Mil21} and the Thom isomorphism
\cite[Theorem~10.4 and Corollary~10.7]{MS74}, we have a
sequence of isomorphisms
\[
 \begin{split}
 \Omega_{4n}^{\Spinc}\otimes\Q
 &\cong\pi_{4n}(M\Spinc)\otimes\Q\\
 &\cong H_{4n}(M\Spinc;\Q)
 \cong H_{4n}(B\Spinc;\Q),
 \end{split}
\]
where $M\Spinc$ is the Thom spectrum of the universal stable
spin$^c$ bundle. The resulting isomorphism is given by the
pushforward of the fundamental class along the
classifying map of the stable normal bundle with
its spin$^c$ structure.
Composing it with the isomorphism induced by the
stable inversion $\iota$ of
Lemma~\ref{lem:stable-inversion}, we obtain the
tangential version
\[
    \Omega_{4n}^{\Spinc}\otimes\Q
    \xrightarrow{\cong}H_{4n}(B\Spinc;\Q),
    \qquad [M]\longmapsto(\tau_M)_*[M],
\]
where $\tau_M\colon M\to B\Spinc$ classifies the stable
tangent bundle with its spin$^c$ structure. 
By the universal coefficient theorem, this induces an
isomorphism
\[
 \begin{split}
 H^{4n}(B\Spinc;\Q)
 &\xrightarrow{\cong}
 \operatorname{Hom}_{\Q}(\Omega_{4n}^{\Spinc}\otimes\Q,\Q),\\
 P&\longmapsto\bigl([M]\longmapsto
           \langle\tau_M^*P,[M]\rangle\bigr).
 \end{split}
\]
Hence, if the characteristic number associated with $P$
vanishes on every closed spin$^c$ $4n$-manifold, then $P=0$
in $H^{4n}(B\Spinc;\Q)$ and thus, by
\eqref{eq:rational-cohomology}, as a polynomial in $\Q[c,p_1,p_2,\ldots]$.
\end{proof}

\section{A finite construction of the twisting bundle}
\label{sec:finite}
Let $M$ be a closed smooth spin$^c$ manifold of dimension $4n$,
and let $L$ be its determinant line bundle.
In this section, we provide a finite construction of the twisting
class in Theorem~\ref{thm:main}.
We use the complexified $KO$-Pontryagin classes of $TM$ to
replace the exterior powers of $T_\C M$ as ring generators,
and those of the underlying real bundle of $L$ to replace
powers of $L$ at the level of indices.
The degree properties of their Chern characters enable us
to reduce the construction to solving a system of linear
congruences.

\subsection{Exterior powers and $KO$-Pontryagin classes}
\label{subsec:KOpclass}
Let $V$ be an oriented real vector bundle of rank $2m$ over a finite CW
complex $X$. 
We shall show that the complexifications of the $KO$-Pontryagin
classes of $V$ generate the same subring of $K^0(X)$ as the
exterior powers of its complexification $V_\C=V\otimes_\R\C$.
The advantage of these generators is that the Chern character
of the $j$th class has no components below degree $4j$, and
its degree-$4j$ component is precisely the ordinary Pontryagin
class $p_j(V)$.
This degree property will be particularly useful in our
subsequent index computations.

Write 
\[
\lambda_t(V)=\sum\limits_{k=0}^{2m}(\Lambda^k V)t^k
\]
for its
total exterior power. Let 
\[
\pi_u(V)=\sum\limits_{j=0}^{\infty}\pi^j(V)u^j \in KO^0(X)[[u]]
\]
be the {\it total $KO$-Pontryagin class} of Anderson, Brown and Peterson~\cite[Section~4]{ABP66}, with
$\pi^0(V)=1$. We use the following expression for the total class.

\begin{lemma}[{\cite[Section~3.1]{Lau03}}]
\label{lem:real-exterior}
Under the change of variable $u=t/(1+t)^2$, we have
\[
   \pi_u(V)= \sum_{j=0}^m \pi^j(V)u^j
    =\frac{\lambda_t(V)}{(1+t)^{2m}}
    \qquad\text{in }KO^0(X)[[t]].
\]
Moreover, $\pi^j(V)=0$ for $j>m$.
\end{lemma}

\begin{proof}
By naturality, it suffices to consider the universal oriented
real vector bundle of rank $2m$ over $BSO(2m)$.
Restriction to a maximal torus $T^m\subset SO(2m)$ followed by
complexification gives an injection
$KO^0(BSO(2m))\longrightarrow K^0(BT^m)$~\cite[Section~3.1]{Lau03}.
It therefore suffices to check the formula on $BT^m$, where the
universal bundle restricts to a sum $W_1\oplus\cdots\oplus W_m$
of oriented real $2$-plane bundles.
For such a bundle $W_i$, we have
\[
    \frac{\lambda_t(W_i)}{(1+t)^2}
    =\frac{1+tW_i+t^2}{(1+t)^2}
    =1+u(W_i-2)
    =\pi_u(W_i),
\]
where the last equality follows from the defining property
of the total $KO$-Pontryagin class
\cite[Appendix~B]{FH21}.
By the Whitney sum formulas for $\lambda_t$ and $\pi_u$,
we obtain
\[
    \frac{\lambda_t(V)}{(1+t)^{2m}}
    =\prod_{i=1}^m\frac{\lambda_t(W_i)}{(1+t)^2}
    =\prod_{i=1}^m\bigl(1+u(W_i-2)\bigr)
    =\pi_u(V).
\]
Since the product is a polynomial in $u$ of degree at most
$m$, both assertions follow.
\end{proof}

Set
\[
    E_j(V)=\pi^j(V)\otimes_\R\C\in K^0(X),
    \qquad 0\leq j\leq m.
\]
Since complexification commutes with exterior powers,
complexifying the equality in Lemma~\ref{lem:real-exterior}
and multiplying by $(1+t)^{2m}$ yields
\begin{equation}\label{eq:lambda-E}
    \lambda_t(V_\C)
    =\sum_{j=0}^m E_j(V)t^j(1+t)^{2m-2j}.
\end{equation}
Comparing the coefficients of $t^j$ for $0\leq j\leq m$,
we obtain
\[
    \Lambda^j V_\C
    =\sum_{i=0}^j\binom{2m-2i}{j-i}E_i(V).
\]
In particular, $E_0(V)=1$ and, since the coefficient of
$E_j(V)$ is $1$, we have the recursion formula 
\begin{equation}\label{eq:exterior-recursion}
    E_j(V)=\Lambda^j V_\C-
    \sum_{i=0}^{j-1}\binom{2m-2i}{j-i}E_i(V),
    \qquad 1\leq j\leq m.
\end{equation}
It follows from \eqref{eq:lambda-E} and
\eqref{eq:exterior-recursion} that the classes $E_j(V)$
and the exterior powers of $V_\C$ generate the same
subring of $K^0(X)$.
Applying this to $V=TM$, where $\dim M=4n$, and recalling
\eqref{eq:LambdaTML}, we obtain
\begin{equation}\label{eq:LambdaTML2}
    \Lambda(TM,L)=\Z[L,E_1(TM),\ldots,E_{2n}(TM)]
    \subseteq K^0(M).
\end{equation}

\begin{lemma}\label{lem:E-character}
Let $\pm x_1,\ldots,\pm x_m$ be the formal Chern roots of $V_\C$.
Then
\[
    \sum_{j=0}^m\ch(E_j(V))u^j
    =\prod_{i=1}^m\bigl(1+u(e^{x_i}+e^{-x_i}-2)\bigr).
\]
In particular, for $1\leq j\leq m$, the components of
$\ch(E_j(V))$ in degrees below $4j$ vanish, and its
degree-$4j$ component is $p_j(V)$.
\end{lemma}

\begin{proof}
By \cite[Appendix~III, Section~4, (12)]{HBJ92}, we have
\[
    \ch(\lambda_t(V_\C))
    =\prod_{i=1}^m(1+te^{x_i})(1+te^{-x_i}).
\]
Under the change of variable $u=t/(1+t)^2$, each pair
of factors satisfies
\[
    \frac{(1+te^{x_i})(1+te^{-x_i})}{(1+t)^2}
    =1+u(e^{x_i}+e^{-x_i}-2).
\]
Combining this equality with \eqref{eq:lambda-E}, we obtain
\[
    \sum_{j=0}^m\ch(E_j(V))u^j=\frac{\ch(\lambda_t(V_\C))}{(1+t)^{2m}}=\prod_{i=1}^m\bigl(1+u(e^{x_i}+e^{-x_i}-2)\bigr).
\]
Since
\[
    e^{x_i}+e^{-x_i}-2=x_i^2+\frac{x_i^4}{12}+\cdots,
\]
the coefficient of $u^j$ has no terms of cohomological
degree below $4j$, and its degree-$4j$ component is the
$j$th elementary symmetric polynomial in
$x_1^2,\ldots,x_m^2$, namely $p_j(V)$.
\end{proof}

For a related use of $KO$-Pontryagin classes in the spin
case of the Hattori--Stong theorem, see
\cite[Section~3.2]{BSD26}.

\subsection{Twists by the determinant line bundle}
\label{subsec:line}
We now turn to the determinant line bundle.
Let $M$ be a closed smooth spin$^c$ manifold of dimension $4n$,
let $L$ be its determinant line bundle, and write $c=c_1(L)$.
Motivated by the degree properties of the classes $E_j(TM)$
established in the preceding subsection, we introduce the
analogous virtual bundle $R=E_1(L_\R)$, where $L_\R$ denotes
the underlying real $2$-plane bundle. Explicitly,
\begin{equation}\label{eq:R}
    R=L+L^{-1}-2\in K^0(M),\qquad
    \ch(R)=e^c+e^{-c}-2=c^2+\frac{c^4}{12}+\cdots.
\end{equation}
Thus, like the Chern characters of the classes $E_j(TM)$,
the Chern character of $R$ is concentrated in degrees
divisible by $4$.
The following lemma shows that, at the level of indices,
powers of $L$ in the twisting classes can be replaced
by integral polynomials in $R$.

\begin{lemma}\label{lem:line-reduction}
Let $U\in\Z[R,E_1(TM),\ldots,E_{2n}(TM)]$.
For every integer $a\geq 0$, we have
\[
 \ind(D_M^c\otimes L^{-a-1}U)=\ind(D_M^c\otimes L^aU)=\ind(D_M^c\otimes P_a(R)U),
\]
where the polynomials $P_a\in\Z[X]$ are defined recursively by
\[
    P_0=1,\qquad P_1=X+1,\qquad
    P_{a+1}=(X+2)P_a-P_{a-1}\quad(a\geq 1).
\]
\end{lemma}

\begin{proof}
For convenience, write
\[
    I_a(U)=\ind(D_M^c\otimes L^aU),
    \qquad a\in\Z.
\]
By Lemma \ref{lem:E-character} and \eqref{eq:R}, the nonzero
components of $\ch(U)$ occur only in degrees divisible
by $4$, and the same holds for $\Ahat(TM)$.
Since $c$ has degree $2$ and $\dim M=4n$, only even powers
of $c$ in $e^{(a+\frac12)c}$ contribute to the index
formula \eqref{eq:index-intro}. Hence
\[
\begin{split}
    I_a(U)
    &=\big\langle e^{(a+\frac12)c}
        \Ahat(TM)\ch(U),[M]\big\rangle\\
    &=\big\langle\cosh\big((a+\tfrac12)c\big)
        \Ahat(TM)\ch(U),[M]\big\rangle\\
    &=I_{-a-1}(U),
\end{split}
\]
where the last equality follows from the evenness of $\cosh$.
This proves the first equality.

For the second equality, we proceed by induction on $a$.
Since
\[
    (R+2)L^a=L^{a+1}+L^{a-1}
    \qquad\text{in }K^0(M),
\]
the additivity of the index implies
\[
    I_{a+1}(U)=I_a((R+2)U)-I_{a-1}(U).
\]
The assertion is immediate for $a=0$.
Taking $a=0$ in the above recurrence and using
$I_{-1}(U)=I_0(U)$, we obtain
\[
\begin{split}
    I_1(U)
    &=I_0((R+2)U)-I_{-1}(U)\\
    &=I_0((R+1)U)\\
    &=I_0(P_1(R)U).
\end{split}
\]
Thus the assertion also holds for $a=1$.

Now suppose that the assertion holds for $a-1$ and $a$
for all $U$ in the given subring.
Since $(R+2)U$ also belongs to this subring,
the induction hypothesis implies 
\[
\begin{split}
    I_{a+1}(U)
    &=I_a((R+2)U)-I_{a-1}(U)\\
    &=I_0(P_a(R)(R+2)U)-I_0(P_{a-1}(R)U)\\
    &=I_0(P_{a+1}(R)U),
\end{split}
\]
where the last equality follows from the defining recurrence
for $P_a$. This completes the induction.
\end{proof}

The preceding results allow us to refine Proposition~\ref{prop:all-functional} by choosing a generating
family better suited to the finite construction of the twisting class in Theorem~\ref{thm:main}.
\begin{proposition}\label{prop:finite-span}
The integral dual of $\Omega_{4n}^{\Spinc}/\tors$ is generated
by the index homomorphisms associated with the twisting classes
\begin{equation}\label{eq:finite-twists}
    R^a\prod_{j=1}^n E_j(TM)^{b_j},
    \qquad a,b_j\geq0,\qquad a+\sum_{j=1}^n jb_j\leq n.
\end{equation}
There are precisely $\sum\limits_{k=0}^n(n-k+1)\mathfrak p(k)$
such monomials, where $\mathfrak p(k)$ denotes the number
of partitions of $k$, with $\mathfrak p(0)=1$.
\end{proposition}

\begin{proof}
By Proposition~\ref{prop:all-functional} and
\eqref{eq:LambdaTML2}, the integral dual is generated by
the index homomorphisms associated with twists of the form
$L^aU$, where $a\geq0$ and $U$ is a monomial in
$E_1(TM),\ldots,E_{2n}(TM)$.
By Lemma~\ref{lem:line-reduction}, these twists may be replaced
by $P_a(R)U$.
Consequently, the integral dual is generated by the index
homomorphisms associated with monomials in
$R,E_1(TM),\ldots,E_{2n}(TM)$.

By \eqref{eq:R} and Lemma~\ref{lem:E-character}, we have
\[
    \left[\ch\left(R^a\prod_{j=1}^{2n}
    E_j(TM)^{b_j}\right)\right]_d=0
    \qquad\text{for } d<4\left(a+\sum_{j=1}^{2n}jb_j\right).
\]
It follows from the index formula \eqref{eq:index-intro}
that the corresponding index vanishes whenever
$a+\sum\limits_{j=1}^{2n}jb_j>n$.
In particular, any monomial involving $E_j(TM)$ with $j>n$
has index $0$. 
Thus it suffices to consider the monomials in
\eqref{eq:finite-twists}.

To count these monomials, fix $k=\sum\limits_{j=1}^n jb_j$.
The choices of the exponents $b_1,\ldots,b_n$ are in
one-to-one correspondence with the partitions of $k$,
with $b_j$ recording the multiplicity of the part $j$.
For each such partition, there are $n-k+1$ choices for $a$.
Summing over $0\leq k\leq n$ proves the stated count.
\end{proof}

\subsection{Reduction to linear congruences}
\label{subsec:finite}
In this subsection, we provide a finite procedure for constructing
the twisting class in Theorem~\ref{thm:main}.
Using the twisting monomials in \eqref{eq:finite-twists},
we reduce the problem to solving a system of linear congruences,
whose solvability is guaranteed by the preceding results.

Fix the universal integral lift $\mu$ of the middle-dimensional
Wu class in Theorem~\ref{thm:main}, and use the same notation
for its rational image in the ring \eqref{eq:rational-cohomology}.
Let $\Lclass_n(p_1,\ldots,p_n)$ denote the degree-$4n$
component of the Hirzebruch $L$-class.
By the Hirzebruch signature theorem~\cite[Theorem~19.4]{MS74}
and the definition of $\sigma_\mu(M)$, the polynomial
\[
    Q=\frac{\Lclass_n(p_1,\ldots,p_n)-\mu^2}{8}
\]
satisfies
\[
    \langle Q(TM,L),[M]\rangle=\frac{\sigma_\mu(M)}8
\]
for every closed spin$^c$ $4n$-manifold $M$ with determinant
line bundle $L$.

For an integral polynomial $F$ in the universal $K$-theory
classes $R,E_1,\ldots,E_n$, define
\[
    J(F)=[e^{c/2}\Ahat\ch(F)]_{4n}
    \in H^{4n}(B\Spinc;\Q),
\]
where $\Ahat$ denotes the total $\widehat A$-class of the
universal stable spin$^c$ bundle.
By the index formula \eqref{eq:index-intro}, we have
\[
    \langle J(F)(TM,L),[M]\rangle
    =\ind(D_M^c\otimes F(TM,L)).
\]
The main step is therefore to construct an integral polynomial
$\Theta'_n$ in $R,E_1,\ldots,E_n$ satisfying
\[
    J(\Theta'_n)=Q.
\]

We divide the twisting monomials in \eqref{eq:finite-twists}
into the following two families:
\[
\begin{aligned}
    \{G_1,\ldots,G_{r_n}\}
    &=\left\{R^a\prod_{j=1}^n E_j^{b_j}
    \;\middle|\; a+\sum_{j=1}^n jb_j=n\right\},\\
    \{F_1,\ldots,F_{s_n}\}
    &=\left\{R^a\prod_{j=1}^n E_j^{b_j}
    \;\middle|\; a+\sum_{j=1}^n jb_j<n\right\}.
\end{aligned}
\]

By \eqref{eq:R} and Lemma~\ref{lem:E-character}, the leading
terms of $\ch(R)$ and $\ch(E_j)$ are $c^2$ and $p_j$, of
degrees $4$ and $4j$, respectively.
When $a+\sum_{j=1}^n jb_j=n$, the Chern character of the
corresponding twisting monomial has no components below
degree $4n$, so only the constant term of $e^{c/2}\Ahat$
contributes to $J$. Hence
\[
    J\left(R^a\prod_{j=1}^n E_j^{b_j}\right)
    =c^{2a}\prod_{j=1}^n p_j^{b_j},
    \qquad a+\sum_{j=1}^n jb_j=n.
\]
Set $m_i=J(G_i)$ for $1\leq i\leq r_n$.
Since $|c|=2$ and $|p_j|=4j$, the right-hand side of the previous equality runs through all monomials of
cohomological degree $4n$ in $\Q[c,p_1,\ldots,p_n]$.
Thus $m_1,\ldots,m_{r_n}$ form the monomial basis of
$H^{4n}(B\Spinc;\Q)$.

For each partition of $k=\sum_{j=1}^n jb_j$, there is
one choice $a=n-k$ in the family of the $G_i$ and there
are $n-k$ choices $0\leq a<n-k$ in the family of the $F_j$.
By the partition count in Proposition~\ref{prop:finite-span},
we obtain
\[
    r_n=\sum_{k=0}^n\mathfrak p(k),\qquad
    s_n=\sum_{k=0}^{n-1}(n-k)\mathfrak p(k).
\]

With respect to the monomial basis $m_1,\ldots,m_{r_n}$,
define the matrix $C=(C_{ij})\in\Q^{r_n\times s_n}$ and
the column vector $\boldsymbol q=(q_i)\in\Q^{r_n}$ by
\[
    J(F_j)=\sum_{i=1}^{r_n}C_{ij}m_i,\qquad
    Q=\sum_{i=1}^{r_n}q_i m_i.
\]
The following lemma reduces the construction of the desired
twisting polynomial to an integrality condition.

\begin{lemma}\label{lem:congruence-reduction}
There exists an integral linear combination $\Theta'_n$
of the twisting monomials in \eqref{eq:finite-twists}
satisfying $J(\Theta'_n)=Q$ if and only if there exists
$\boldsymbol z\in\Z^{s_n}$ such that
\[
    \boldsymbol q-C\boldsymbol z\in\Z^{r_n}.
\]
For each such $\boldsymbol z$, the required polynomial
is given by
\[
    \Theta'_n=\sum_{j=1}^{s_n} z_jF_j+
              \sum_{i=1}^{r_n}r_iG_i,
    \qquad
    \boldsymbol r=\boldsymbol q-C\boldsymbol z.
\]
\end{lemma}

\begin{proof}
Since $J(G_i)=m_i$, the coefficient matrix of the images
under $J$ of the ordered twisting monomials
$F_1,\ldots,F_{s_n},G_1,\ldots,G_{r_n}$ with respect to the
monomial basis $m_1,\ldots,m_{r_n}$ is
\[
    \bigl(C\mid I_{r_n}\bigr).
\]
Consequently, for $\boldsymbol z\in\Z^{s_n}$ and
$\boldsymbol r\in\Z^{r_n}$, we have
\[
    J\left(\sum_{j=1}^{s_n} z_jF_j+
           \sum_{i=1}^{r_n}r_iG_i\right)=Q
    \quad\Longleftrightarrow\quad
    C\boldsymbol z+\boldsymbol r=\boldsymbol q.
\]
For a given $\boldsymbol z\in\Z^{s_n}$, the latter equation
has an integral solution $\boldsymbol r$ if and only if 
$\boldsymbol q-C\boldsymbol z\in\Z^{r_n}$, in which case
it is uniquely determined.
\end{proof}

By clearing denominators, we can reformulate the integrality
condition in Lemma \ref{lem:congruence-reduction} as a finite
system of linear congruences, whose solvability is established
in the following theorem.

\begin{theorem}\label{thm:finite}
Let $d$ be a positive integer such that $dC$ and
$d\boldsymbol q$ have integral entries.
Then the system of congruences
\begin{equation}\label{eq:congruence}
    (dC)\boldsymbol z\equiv d\boldsymbol q\pmod d,
    \qquad \boldsymbol z\in\{0,1,\ldots,d-1\}^{s_n},
\end{equation}
admits a solution.
For any such solution, the vector
$\boldsymbol r=\boldsymbol q-C\boldsymbol z$ has integral
entries, and the integral polynomial
\[
    \Theta'_n=\sum_{j=1}^{s_n} z_jF_j+
              \sum_{i=1}^{r_n}r_iG_i
\]
in $R,E_1,\ldots,E_n$ satisfies the universal identity
\begin{equation}\label{eq:universal-identity}
    [e^{c/2}\Ahat\ch(\Theta'_n)]_{4n}=Q.
\end{equation}
\end{theorem}

\begin{proof}
By Lemma~\ref{lemma:bordism-functional}, the assignment
$[M]\mapsto\sigma_\mu(M)/8$ defines an element of the
integral dual of $\Omega_{4n}^{\Spinc}/\tors$.
It follows from Proposition~\ref{prop:finite-span} that
there exists an integral linear combination $F$ of the
twisting monomials in \eqref{eq:finite-twists} such that
\[
    \ind(D_M^c\otimes F)
    =\frac{\sigma_\mu(M)}8
\]
for every closed spin$^c$ $4n$-manifold $M$.
By Lemma~\ref{lem:rational-detection}, this equality of
characteristic numbers implies $J(F)=Q$.
Hence Lemma~\ref{lem:congruence-reduction} guarantees
the existence of $\boldsymbol z'\in\Z^{s_n}$ satisfying
\[
    \boldsymbol q-C\boldsymbol z'\in\Z^{r_n}.
\]

For any $\boldsymbol z\in\Z^{s_n}$, we have
\[
\begin{split}
    \boldsymbol q-C\boldsymbol z\in\Z^{r_n}
    &\quad\Longleftrightarrow\quad
    d\boldsymbol q-(dC)\boldsymbol z\in d\Z^{r_n}\\
    &\quad\Longleftrightarrow\quad
    (dC)\boldsymbol z\equiv d\boldsymbol q\pmod d.
\end{split}
\]
In particular, $\boldsymbol z'$ satisfies the congruences.
Since $dC$ has integral entries, replacing each coordinate
of $\boldsymbol z'$ by its least nonnegative residue
modulo $d$ yields a solution of \eqref{eq:congruence}.

Moreover, any solution of \eqref{eq:congruence} satisfies $\boldsymbol q-C\boldsymbol z\in\Z^{r_n}$.
By Lemma~\ref{lem:congruence-reduction}, the resulting
integral polynomial $\Theta'_n$ satisfies $J(\Theta'_n)=Q$,
which is precisely \eqref{eq:universal-identity}.
\end{proof}

\begin{remark}\label{rem:nonunique}
The twisting polynomial constructed above realizing \(Q\) need not be unique. 
Two pairs of integral coefficient vectors
$(\boldsymbol z,\boldsymbol r)$ and
$(\boldsymbol z',\boldsymbol r')$ determine the same
universal index polynomial if and only if
\[
    C(\boldsymbol z-\boldsymbol z')
    +(\boldsymbol r-\boldsymbol r')=0.
\]
By Lemma~\ref{lem:rational-detection}, this condition is
equivalent to the equality of the associated indices on
every closed spin$^c$ $4n$-manifold.
The corresponding twisting classes need not, however,
coincide in $K^0(M)$.
\end{remark}

We now complete the proof of Theorem~\ref{thm:main}.

\begin{proof}[Proof of the constructive part of Theorem~\ref{thm:main}]
With a fixed ordering of the twisting monomials, the matrix
$C$ depends only on $n$, while the vector $\boldsymbol q$
depends only on $n$ and the rational image of $\mu$.
Take $d$ to be the least common multiple of the denominators
of their entries.
By Theorem~\ref{thm:finite}, a solution $\boldsymbol z$ of
\eqref{eq:congruence} can be found by a finite search in a
fixed order. Together with
$\boldsymbol r=\boldsymbol q-C\boldsymbol z$, this determines
an integral polynomial $\Theta'_n$ in $R,E_1,\ldots,E_n$
satisfying \eqref{eq:universal-identity}.

Substituting $R=L+L^{-1}-2$, we express $\Theta'_n$ as a
Laurent polynomial in $L$ with coefficients in
$\Z[E_1,\ldots,E_n]$.
By Lemma~\ref{lem:line-reduction}, replacing each term
$L^{-b}U$ with $b\geq1$ by $L^{b-1}U$ leaves the index
unchanged and yields an integral polynomial in
$L,E_1,\ldots,E_n$.
Using the recursion \eqref{eq:exterior-recursion}, we then
express this polynomial as an integral polynomial $\Theta_n$
in $L$ and the exterior powers of the complexified
tangent bundle.

By \eqref{eq:universal-identity} and the index formula
\eqref{eq:index-intro}, we have
\[
\begin{split}
    \ind(D_M^c\otimes\Theta_n)
    &=\ind(D_M^c\otimes\Theta'_n)\\
    &=\langle Q(TM,L),[M]\rangle\\
    &=\frac{\sigma_\mu(M)}8.
\end{split}
\]
All steps in the construction of $\Theta_n$ are finite
and depend only on $n$ and the rational image of $\mu$.
This completes the proof.
\end{proof}

\begin{remark}\label{rem:general-construction}
The construction is not restricted to the particular
characteristic polynomial $Q$ associated with
$\sigma_\mu(M)/8$.
More generally, let $P\in H^{4n}(B\Spinc;\Q)$ be such that
\[
    \langle P(TM,L),[M]\rangle\in\Z
\]
for every closed spin$^c$ $4n$-manifold $M$.
By bordism invariance of characteristic numbers, the
assignment
\[
    [M]\longmapsto\langle P(TM,L),[M]\rangle
\]
defines an element of the integral dual of
$\Omega_{4n}^{\Spinc}/\tors$.
Hence Theorem~\ref{thm:finite} and its proof apply with
$Q$ replaced by $P$.
In particular, the same matrix $C$ can be used, with
$\boldsymbol q$ replaced by the coefficient vector of $P$
in the monomial basis $m_1,\ldots,m_{r_n}$.

Following the same procedure as in the proof of
Theorem~\ref{thm:main}, we obtain an integral polynomial
$\Theta_P$ in $L$ and the exterior powers of the
complexified tangent bundle such that
\[
    \ind(D_M^c\otimes\Theta_P)
    =\langle P(TM,L),[M]\rangle
\]
for every closed spin$^c$ $4n$-manifold $M$.
Moreover, $\Theta_P$ can be chosen to depend only on $n$
and $P$, and can be explicitly constructed by a finite
procedure based on solving a system of linear congruences.
\end{remark}

\section{Index formulas for variations of the Wu lift}
\label{sec:external}

Let $M$ be a closed smooth spin$^c$ manifold of dimension $4n$
with determinant line bundle $L$ and determinant class
$c=c_1(L)$.
Let $\mu\in H^{2n}(M;\Z)$ be an integral lift of the
tangential Wu class $v_{2n}(TM)$.
In this section, we prove Theorem~\ref{thm:variation} by realizing
the quadratic refinement
\[
    q_\mu(x)=\frac{\sigma_\mu(M)-\sigma_{\mu-2x}(M)}8
    =\frac12\langle x^2-\mu x,[M]\rangle,
    \qquad x\in H^{2n}(M;\Z),
\]
as the index of a twisted spin$^c$ Dirac operator.

We first use the stable Adams-Chern characters \cite{Ad61} to construct
the natural operation $B_n$ and establish its quadraticity
in integral $K$-theory.
The index of $D_M^c\otimes B_n(-x)$ in Theorem~\ref{thm:variation} involves the self-intersection
of $x$ and its pairing with $T_n[e^{c/2}\Ahat(TM)]_{2n}$.
This leads us to establish a spin$^c$ extension of the
classical Todd--Wu formula of Atiyah and Hirzebruch
\cite[Section~2.11, (18)]{AH61}.
By applying the stable Adams-Chern characters to the
$K$-theory Thom orientation, we construct a universal
integral Wu lift $\mu^{\mathrm{Td}}$ having the required
rational image.
The quadraticity of $B_n$ allows us to pass from this
universal lift to an arbitrary integral Wu lift. 
Finally, combining Theorems~\ref{thm:main} and~\ref{thm:variation},
we obtain an index formula for the modified signature itself
associated with an arbitrary integral Wu lift.

Throughout this section, we use the representability of
ordinary cohomology for spaces and spectra:
\[
    H^k(Y;A)\cong[Y,K(A,k)],\qquad
    H^k(E;A)\cong[E,\Sigma^k HA],
\]
where $Y$ is a CW complex, $E$ is a spectrum, and
$K(A,k)$ and $HA$ denote the Eilenberg-Mac Lane space
and spectrum associated with an abelian group $A$,
respectively.
We use the same notation for a cohomology class and its
representing map.

Let $\Sigma^\infty$ denote the suspension spectrum functor
and $\Omega^\infty$ its right adjoint, the infinite loop
space functor.
For a based CW complex $Y$, we write
\[
    \widetilde E_i(Y)=\pi_i(E\wedge\Sigma^\infty Y)
\]
for the reduced generalized homology associated with a
spectrum $E$.
For $\alpha\in H^k(E;A)$, we write
\begin{equation}\label{eq:induced-homology}
    \alpha_*\colon\widetilde E_i(Y)
    \longrightarrow\widetilde{(HA)}_{i-k}(Y)
    \cong\widetilde H_{i-k}(Y;A)
\end{equation}
for the homomorphism in homology induced by the representing
map $\alpha\colon E\to\Sigma^k HA$.

We write $KU$ and $ku$ for the periodic and connective
complex $K$-theory spectra, respectively, and use
$\widetilde K_i(Y)=\widetilde{KU}_i(Y)$.
For an integral homology or cohomology class $\alpha$,
we also write $\bar\alpha=\rho_2(\alpha)$ for its mod-$2$
reduction.

\subsection{A natural quadratic operation in \texorpdfstring{$K$}{K}-theory}
\label{subsec:B-operation}

Let $Y$ be a finite CW complex of dimension at most $4n$.
Our aim is to associate to each class $z\in H^{2n}(Y;\Z)$
a reduced $K$-theory class $B_n(z)$, naturally with respect
to pullbacks, such that
\[
    B_n(z)\in\widetilde K^0(Y),\qquad
    \ch(B_n(z))=\frac{T_nz+z^2}{2}.
\]
Here
\[
    T_n=\prod_{p\ \mathrm{prime}}p^{\lfloor n/(p-1)\rfloor}
\]
is the least common denominator of the coefficients of the
$n$-th Todd polynomial, as recalled in the Introduction~\cite[Section~3.7, Lemma and (19)]{AH61}.

The key ingredient in our construction is the integral Chern
character theorem of Adams~\cite{Ad61}.
We reduce the construction to an integrality condition on
the pairings of the desired quadratic expression with the
image of the homological Chern character, and verify this
condition using the theorem.

To ensure naturality, we carry out the construction on a
finite skeleton of $K(\Z,2n)$.
Choose a CW model of finite type for $K(\Z,2n)$ obtained
from $S^{2n}$ by attaching cells of dimension at least
$2n+2$, and let
\[
    X_n=K(\Z,2n)^{(4n+1)}
\]
be its $(4n+1)$-skeleton.
Let $u\in H^{2n}(K(\Z,2n);\Z)$ denote the fundamental
class, and use the same notation for its restrictions
to the skeleta. 
By representability and cellular approximation, we have
natural bijections
\begin{equation}\label{eq:Xn-representability}
    [Y,X_n]\xrightarrow{\cong}[Y,K(\Z,2n)]
    \xrightarrow{\cong}H^{2n}(Y;\Z),
    \qquad [f]\longmapsto f^*(u),
\end{equation}
for every CW complex $Y$ of dimension at most $4n$.
We shall freely use this correspondence throughout
this subsection.

It therefore suffices to construct a universal class
$B_n\in\widetilde K^0(X_n)$ satisfying
\[
    \ch(B_n)=\frac{T_nu+u^2}{2}.
\]
Such a class defines a natural operation, denoted by
$B_n(-)$, by setting $B_n(z)=f^*(B_n)$ for any map
$f\colon Y\to X_n$ representing $z$.

We first fix the notation for the stable Chern characters.
Let $\beta\in\pi_2(KU)$ be the Bott element.
Recall that the Chern character is represented by a
multiplicative map of spectra~\cite[Part~III, Section~6]{Ad74}
\[
    \ch\colon KU\longrightarrow
    H(\pi_*(KU)\otimes\Q)
    \cong H(\Q[b,b^{-1}]),
\]
where $H(\Q[b,b^{-1}])$ is the graded Eilenberg-Mac Lane
spectrum associated with $\Q[b,b^{-1}]$, with $b$ of
homotopy degree $2$, and $\pi_*(\ch)(\beta)=b$.
Under the decomposition
\[
    H(\Q[b,b^{-1}])
    \simeq\prod_{j\in\Z}\Sigma^{2j}H\Q,
\]
we write
\[
    \ch=\sum_{j\in\Z}\ch_j b^j,\qquad
    \ch_j\in H^{2j}(KU;\Q).
\]
We also use $\ch_j$ to denote its restriction to $ku$
along the connective cover map $ku\to KU$.
Let $\Sq^i$ denote the $i$-th Steenrod square and $\chi$
the canonical anti-automorphism (antipode) of the
mod-$2$ Steenrod algebra.

The following lemma is a stable formulation of the results
of Adams~\cite{Ad61}, using the Adams-Chern characters
described in~\cite[p.~304]{An83}.
It provides integral lifts of the stable rational Chern
characters after multiplication by the Todd numbers
and relates their reductions modulo $2$ to Steenrod
operations.
Both properties are essential to our integrality argument.
We sketch a proof for completeness, as the lemma will
also be used in the next subsection.

\begin{lemma}\label{lem:stable-adams-characters}
There exist integral cohomology classes
\[
    \mathrm{ac}_j\in H^{2j}(ku;\Z),\qquad j\geq0,
\]
called the stable Adams-Chern characters, satisfying
\begin{equation}\label{eq:stable-adams-characters}
    (\mathrm{ac}_j)_\Q=T_j\ch_j,\qquad
    \rho_2(\mathrm{ac}_j)
    =\bigl(\chi(\Sq^{2j})\circ\rho_2\bigr)(\mathrm{ac}_0),
\end{equation}
where $T_0=1$.
\end{lemma}

\begin{proof}
Fix $j\geq0$ and let $q$ be sufficiently large.
Let $ku_{2q}=\Omega^\infty\Sigma^{2q}ku$ denote the
$(2q)$-th representing space of $ku$, and let
\[
    \varepsilon_q\colon
    \Sigma^\infty ku_{2q}\longrightarrow\Sigma^{2q}ku
\]
be the map adjoint to the identity map of $ku_{2q}$.
By the Freudenthal suspension theorem, together with
the suspension isomorphism, $\varepsilon_q$ induces
isomorphisms
\[
    \varepsilon_q^*\colon H^{2i}(ku;A)
    \xrightarrow{\cong}
    \widetilde H^{2q+2i}(ku_{2q};A),
    \qquad i=0,j,\quad A=\Z,\Z/2.
\]

By Bott periodicity, $ku_{2q}$ is homotopy equivalent to
the $(2q-1)$-connected cover of $BU$.
Under this identification, the integral characteristic
classes constructed by Adams~\cite[Theorem~2]{Ad61}
can be regarded as classes
\[
    \ch_{q,j}\in H^{2q+2j}(ku_{2q};\Z).
\]
These classes are compatible with the double cohomology
suspensions associated with the structure maps
$\Sigma^2ku_{2q}\to ku_{2q+2}$.
As explained in the proof of \cite[Theorem~4.3]{An83},
they determine the stable classes $\mathrm{ac}_j$
satisfying
\[
    (\mathrm{ac}_j)_\Q=T_j\ch_j,\qquad
    \varepsilon_q^*(\mathrm{ac}_j)=\ch_{q,j}.
\]

Taking $p=2$ in \cite[Theorem~2(5)]{Ad61}, we obtain
\[
    \rho_2(\ch_{q,j})
    =\frac{T_j}{2^j}
    \bigl(\chi(\Sq^{2j})\circ\rho_2\bigr)(\ch_{q,0})
    =\bigl(\chi(\Sq^{2j})\circ\rho_2\bigr)(\ch_{q,0}),
\]
where the last equality follows from the fact that
$T_j/2^j$ is odd.
By naturality of reduction modulo $2$ and Steenrod operations,
we have
\[
\begin{split}
    \varepsilon_q^*(\rho_2(\mathrm{ac}_j))
    &=\rho_2(\ch_{q,j})\\
    &=\bigl(\chi(\Sq^{2j})\circ\rho_2\bigr)(\ch_{q,0})\\
    &=\varepsilon_q^*
      \bigl((\chi(\Sq^{2j})\circ\rho_2)(\mathrm{ac}_0)\bigr).
\end{split}
\]
Since $\varepsilon_q^*$ is injective, the second identity
in \eqref{eq:stable-adams-characters} follows.
\end{proof}

We next characterize the image of the cohomological Chern
character by an integrality condition involving the
homological Chern character.

Let $\ch_*$ denote the homological Chern character induced
by the map of spectra $\ch\colon KU\longrightarrow H(\Q[b,b^{-1}])$. 
    We write $\widetilde H^{\mathrm{ev}}$ and
$\widetilde H_{\mathrm{ev}}$ for the direct sums of reduced
ordinary cohomology and homology groups in even degrees,
respectively.
In particular, in degree $0$ we have
\[
    \ch_*\colon\widetilde K_0(X)
    \longrightarrow\widetilde H_{\mathrm{ev}}(X;\Q).
\]
We write $\langle-,-\rangle_H$ for the ordinary Kronecker
pairing, summed over degrees when appropriate.

\begin{lemma}\label{lem:chern-character-image}
Let $X$ be a finite based CW complex.
A class $\alpha\in\widetilde H^{\mathrm{ev}}(X;\Q)$ lies
in the image of the Chern character
\[
    \ch\colon\widetilde K^0(X)
    \longrightarrow\widetilde H^{\mathrm{ev}}(X;\Q)
\]
if and only if
\[
    \langle\alpha,\ch_*(t)\rangle_H\in\Z
\]
for every $t\in\widetilde K_0(X)$.
\end{lemma}

\begin{proof}
By the universal coefficient theorem~\cite[Theorem~5.1]{JL13},
the $K$-theory pairing $\langle-,-\rangle_K$ induces
an isomorphism
\[
    \widetilde K^0(X)/\tors
    \cong\operatorname{Hom}(\widetilde K_0(X),\Z).
\]
The compatibility of the Chern characters with the
pairings is expressed by the commutative diagram
\[
\xymatrix@C=3em@R=3em{
    \widetilde K^0(X)\times\widetilde K_0(X)
    \ar[r]^-{\langle-,-\rangle_K}
    \ar[d]_{\ch\times\ch_*}
    & \Z \ar@{^{(}->}[d]\\
    \widetilde H^{\mathrm{ev}}(X;\Q)
    \times\widetilde H_{\mathrm{ev}}(X;\Q)
    \ar[r]_-{\langle-,-\rangle_H}
    & \Q.
}
\]
The necessity of the integrality condition follows
immediately from this diagram.

Conversely, suppose that
$\langle\alpha,\ch_*(t)\rangle_H\in\Z$ for every
$t\in\widetilde K_0(X)$.
By the above isomorphism, there exists a class
$B\in\widetilde K^0(X)$ representing the homomorphism
\[
    \widetilde K_0(X)\longrightarrow\Z,\qquad
    t\longmapsto\langle\alpha,\ch_*(t)\rangle_H
\]
under the $K$-theory pairing.
Commutativity of the diagram implies
\[
    \langle\ch(B)-\alpha,\ch_*(t)\rangle_H=0
\]
for every $t\in\widetilde K_0(X)$.
Since $\ch_*$ is a rational isomorphism and the rational
Kronecker pairing is nondegenerate, we obtain
$\ch(B)=\alpha$.
\end{proof}

Combining the preceding two lemmas, we now establish
the existence of the desired universal $K$-theory class.

\begin{lemma}\label{lem:B-universal}
There exists a class $B_n\in\widetilde K^0(X_n)$ satisfying
\[
    \ch(B_n)=\frac{T_nu+u^2}{2}.
\]
\end{lemma}

\begin{proof}
By Lemma~\ref{lem:chern-character-image}, it suffices
to show that
\[
    \left\langle
        \frac{T_nu+u^2}{2},\ch_*(t)
    \right\rangle_H\in\Z
\]
for every $t\in\widetilde K_0(X_n)$.

To apply Lemma~\ref{lem:stable-adams-characters}, we first
relate connective and periodic $K$-homology.
The cofiber $KU/ku$ of the connective cover map $ku\to KU$
satisfies $\pi_i(KU/ku)=0$ for $i\geq-1$.
Since $\dim X_n\leq 4n+1$, the Atiyah-Hirzebruch spectral
sequence shows 
\[
    \widetilde{(KU/ku)}_i(X_n)=0
    \qquad\text{for }i\geq4n.
\]
By the long exact sequence in homology associated with the
cofiber sequence $ku\to KU\to KU/ku$ and Bott periodicity,
both maps in the top row of the following diagram are
isomorphisms:
\[
\xymatrix@C=3em@R=3em{
    \widetilde{ku}_{4n}(X_n)
    \ar[r]^-{\cong}
    \ar[d]_{(\ch_j)_*}
    & \widetilde{KU}_{4n}(X_n)
    \ar[r]^-{\cdot\beta^{-2n}}_-{\cong}
    & \widetilde K_0(X_n)
    \ar[d]^{\ch_*}\\
    \widetilde H_{4n-2j}(X_n;\Q)
    & & \widetilde H_{\mathrm{ev}}(X_n;\Q)
    \ar[ll]^-{[-]_{4n-2j}},
}
\]
where $\cdot\beta^{-2n}$ denotes multiplication by the
indicated power of the Bott element $\beta\in\pi_2(KU)$.
The diagram commutes for $0\leq j<2n$ by the definition
of $\ch_j$, the multiplicativity of the Chern character
and the identity $\pi_*(\ch)(\beta)=b$.
We use the same notation $t$ for a class in
$\widetilde K_0(X_n)$ and its preimages under the
isomorphisms in the top row.

Consider the stable Adams-Chern characters
$\mathrm{ac}_0\in H^0(ku;\Z)$ and
$\mathrm{ac}_n\in H^{2n}(ku;\Z)$.
The induced homomorphisms in \eqref{eq:induced-homology}
give integral homology classes
\[
    t_{4n}=(\mathrm{ac}_0)_*(t)\in H_{4n}(X_n;\Z),
    \qquad
    t_{2n}=(\mathrm{ac}_n)_*(t)\in H_{2n}(X_n;\Z).
\]
Combining the first identity in
\eqref{eq:stable-adams-characters} with the above
commutative diagram, we obtain
\[
\begin{split}
    (t_{4n})_\Q
    &=(\ch_0)_*(t)=[\ch_*(t)]_{4n},\\
    (t_{2n})_\Q
    &=T_n(\ch_n)_*(t)=T_n[\ch_*(t)]_{2n}.
\end{split}
\]
Consequently,
\[
    \left\langle\frac{T_nu+u^2}{2},\ch_*(t)\right\rangle_H
    =\frac{\langle u,t_{2n}\rangle_H+
           \langle u^2,t_{4n}\rangle_H}{2}.
\]
Since both pairings in the numerator are integral, it remains
to show that they are congruent modulo $2$.

Recall that $\bar{x}=\rho_2(x)$.
By the second identity in \eqref{eq:stable-adams-characters}
and functoriality of the induced homomorphisms in homology,
we have
\[
    \bar{t}_{2n}
    =\bigl(\chi(\Sq^{2n})\bigr)_*(\bar{t}_{4n}).
\]
With respect to the mod-$2$ Kronecker pairing, the homology
operation induced by $\chi(\Sq^{2n})$ is adjoint to the
cohomology operation $\Sq^{2n}$~\cite[Section~2]{DHH11}.
Thus
\[
\begin{split}
    \langle\bar{u},\bar{t}_{2n}\rangle_H
    &=\left\langle\bar{u},
       \bigl(\chi(\Sq^{2n})\bigr)_*(\bar{t}_{4n})
       \right\rangle_H\\
    &=\langle\Sq^{2n}(\bar{u}),\bar{t}_{4n}\rangle_H\\
    &=\langle\bar{u}^{\,2},\bar{t}_{4n}\rangle_H.
\end{split}
\]
This proves the required integrality and hence, by
Lemma~\ref{lem:chern-character-image}, the existence of $B_n$.
\end{proof}

Fix a universal class $B_n$ as in Lemma~\ref{lem:B-universal}.
For each $z\in H^{2n}(Y;\Z)$, choose a map
$f\colon Y\to X_n$ with $f^*(u)=z$ and define
\[
    B_n(z)=f^*(B_n)\in\widetilde K^0(Y).
\]
By \eqref{eq:Xn-representability}, this definition is
independent of the choice of $f$.
For any map $g\colon Y'\to Y$ between finite CW complexes
of dimension at most $4n$, the composite $f\circ g$
represents $g^*(z)$, and hence
\[
    B_n(g^*(z))=(f\circ g)^*(B_n)=g^*(B_n(z)).
\]
Thus $B_n(-)$ is natural with respect to pullbacks.
The constant map to the basepoint shows $B_n(0)=0$,
and the naturality of $\ch$ yields
\[
    \ch(B_n(z))=\frac{T_nz+z^2}{2}.
\]

We next establish the quadratic property of $B_n(-)$.
For $x,y\in H^{2n}(Y;\Z)$, the above identity implies 
\[
    \ch\bigl(B_n(x+y)-B_n(x)-B_n(y)\bigr)=xy.
\]
To identify this difference in $\widetilde K^0(Y)$,
we shall use the fact that the cup product $xy$ can
be represented by a map $Y\to S^{4n}$.

Choose an orientation class $\omega\in H^{4n}(S^{4n};\Z)$
and let $\beta_{4n}\in\widetilde K^0(S^{4n})$ be the
Bott generator satisfying $\ch(\beta_{4n})=\omega_\Q$.
Since $\dim Y\leq4n$, the cohomotopy set $[Y,S^{4n}]$
is already in the stable range~\cite[p.~203]{DK01}.
The Hopf--Whitney theorem~\cite[Theorem~4]{Wh37} implies 
a natural isomorphism of abelian groups
\[
    [Y,S^{4n}]\xrightarrow{\cong}H^{4n}(Y;\Z),
    \qquad [h]\longmapsto h^*(\omega).
\]
By additivity of composition in the stable homotopy
category, we obtain a natural homomorphism
\[
    b_Y\colon H^{4n}(Y;\Z)\longrightarrow\widetilde K^0(Y),
    \qquad z\longmapsto h^*(\beta_{4n}),
\]
where $h\colon Y\to S^{4n}$ satisfies $h^*(\omega)=z$.

\begin{proposition}\label{prop:B-quadratic}
Let $Y$ be a finite CW complex of dimension at most $4n$.
For any $z\in H^{4n}(Y;\Z)$, we have
\[
    \ch(b_Y(z))=z_\Q.
\]
Moreover, for any $x,y\in H^{2n}(Y;\Z)$, we have
\[
    B_n(x+y)-B_n(x)-B_n(y)=b_Y(xy).
\]
\end{proposition}

\begin{proof}
Let $h\colon Y\to S^{4n}$ satisfy $h^*(\omega)=z$.
By the definition of $b_Y$, we have
\[
    \ch(b_Y(z))=\ch(h^*(\beta_{4n}))=h^*(\ch(\beta_{4n}))=h^*(\omega_\Q)=z_\Q.
\]

We prove the quadratic identity first for a universal
pair of cohomology classes and then deduce the general
case by naturality.

Let $P$ be the $4n$-skeleton of $X_n\times X_n$ with
respect to the product CW structure, and set
$W=P\cap(X_n\vee X_n)$.
For $i=1,2$, let $u_i=p_i^*(u)$, where
\[
    p_i\colon P\hookrightarrow X_n\times X_n
    \xrightarrow{\operatorname{pr}_i}X_n.
\]
Since the only cell of $P$ outside $W$ is the product
of the two bottom $2n$-cells, we have the quotient map
\[
    q\colon P\longrightarrow P/W\cong S^{4n}.
\]
Choosing the last identification in accordance with
the product orientation determined by $u$, we have
\[
    q^*(\omega)=u_1u_2.
\]

By naturality of $B_n$ and the fact that $B_n(0)=0$, the class
\[
    \delta=B_n(u_1+u_2)-B_n(u_1)-B_n(u_2)
    \in\widetilde K^0(P)
\]
restricts to $0$ on both wedge summands of $W$, and hence
on $W$ itself.
The cofibration $W\hookrightarrow P\xrightarrow{q}S^{4n}$
induces an exact sequence
\[
    \widetilde K^0(S^{4n})
    \xrightarrow{q^*}\widetilde K^0(P)
    \longrightarrow\widetilde K^0(W).
\]
Thus $\delta=q^*(k\beta_{4n})$ for some $k\in\Z$.
Comparing Chern characters, we obtain
\[
    u_1u_2=\ch(\delta)
    =kq^*(\omega_\Q)=ku_1u_2
\]
in $H^{4n}(P;\Q)$.
Since the restriction of $u_1u_2$ to
$S^{2n}\times S^{2n}\subset P$ generates its top-degree
integral cohomology, we conclude that $k=1$.
Hence
\[
    B_n(u_1+u_2)-B_n(u_1)-B_n(u_2)
    =q^*(\beta_{4n})=b_P(u_1u_2).
\]

For arbitrary $x,y\in H^{2n}(Y;\Z)$, by
\eqref{eq:Xn-representability} and cellular approximation,
there is a map $g\colon Y\to P$ such that
$g^*(u_1)=x$ and $g^*(u_2)=y$.
By naturality of $B_n$ and $b_Y$, we obtain
\[
\begin{split}
    B_n(x+y)-B_n(x)-B_n(y)
    &=g^*\bigl(B_n(u_1+u_2)-B_n(u_1)-B_n(u_2)\bigr)\\
    &=g^*(b_P(u_1u_2))\\
    &=b_Y(xy),
\end{split}
\]
as required.
\end{proof}

We now specialize Proposition~\ref{prop:B-quadratic} to
closed oriented manifolds.
The following corollary establishes the independence
property of the twisting class and, in the spin$^c$ case,
an index formula for the correction term $b_M(ax)$.
Both will be used in the proof of
Theorem~\ref{thm:variation} in the next subsection.

\begin{corollary}\label{cor:B-choice}
Let $M$ be a closed oriented $4n$-manifold.
For $a,x\in H^{2n}(M;\Z)$, the identity
\[
    B_n(a-x)-B_n(a)=B_n(-x)-b_M(ax)
\]
holds in $\widetilde K^0(M)$, and this class depends
only on $a_\Q$ and $x$. In particular, it depends only
on $2a$ and $x$.

If, moreover, $M$ is a spin$^c$ manifold, then
\[
    \ind(D_M^c\otimes b_M(z))=\langle z,[M]\rangle
\]
for every $z\in H^{4n}(M;\Z)$.
\end{corollary}

\begin{proof}
Applying Proposition~\ref{prop:B-quadratic} to $a$ and
$-x$, we obtain
\[
    B_n(a-x)-B_n(a)=B_n(-x)+b_M(-ax)=B_n(-x)-b_M(ax).
\]
If $a_\Q=a'_\Q$ for some $a'\in H^{2n}(M;\Z)$,
then $a-a'$ is a torsion class.
Since $H^{4n}(M;\Z)$ is torsion-free by Poincar\'e
duality, we have $ax=a'x$, which proves the asserted
independence.

If $M$ is spin$^c$, then by the index formula
\eqref{eq:index-intro} and
Proposition~\ref{prop:B-quadratic}, we have
\[
\begin{split}
    \ind(D_M^c\otimes b_M(z))
    &=\langle e^{c/2}\Ahat(TM)\ch(b_M(z)),[M]\rangle\\
    &=\langle e^{c/2}\Ahat(TM)z_\Q,[M]\rangle\\
    &=\langle z,[M]\rangle,
\end{split}
\]
where the last equality follows from the fact that $z$
is of degree $4n$. 
\end{proof}

\subsection{The spin$^c$ Todd--Wu formula and index realization}
\label{subsec:toddwu}
In this subsection, we prove Theorem~\ref{thm:variation}
using the operation $B_n(-)$ constructed in the preceding subsection.

Let $M$ be a closed spin$^c$ manifold of dimension $4n$,
let $L$ be its determinant line bundle, and write $c=c_1(L)$.
For $x\in H^{2n}(M;\Z)$, we have
\[
    \ch(B_n(-x))=\frac{x^2-T_nx}{2}.
\]
Since this Chern character has components only in degrees
$2n$ and $4n$, only the degree-$0$ and degree-$2n$ components
of $e^{c/2}\Ahat(TM)$ contribute to the index formula
\eqref{eq:index-intro}. Thus
\begin{equation}\label{eq:Bn-reference-index}
    \ind(D_M^c\otimes B_n(-x))
    =\frac12\big\langle
        x^2-T_n[e^{c/2}\Ahat(TM)]_{2n}\,x,[M]
      \big\rangle.
\end{equation}
Comparing \eqref{eq:Bn-reference-index} with the formula
for $q_\mu(x)$, we are led to seek an integral lift of
the tangential Wu class $v_{2n}(TM)$ whose rational image
is $T_n[e^{c/2}\Ahat(TM)]_{2n}$.

The existence of such a universal lift extends the
classical Todd--Wu formula of Atiyah and Hirzebruch
\cite[Section~2.11, (18)]{AH61} to spin$^c$ vector bundles.
We establish this extension by applying the stable
Adams-Chern characters to the complex $K$-theory Thom
class. For this purpose, we first recall the relation
between Thom classes in complex $K$-theory and ordinary
cohomology.

Let $\xi$ be a spin$^c$ vector bundle of rank $2r$ over a
CW complex $X$, and let $\operatorname{Th}(\xi)$ denote its
Thom space.
By \cite[Theorem~12.3(ii)]{ABS64}, there is a $K$-theory
Thom class
\[
    \tau_\xi\in\widetilde K^0(\operatorname{Th}(\xi))
\]
whose restriction to each Thom fibre is a Bott generator.
Multiplication by $\tau_\xi$ induces the Thom isomorphism
\[
    K^i(X)\xrightarrow{\cong}
    \widetilde K^i(\operatorname{Th}(\xi)).
\]
Following~\cite[Sections~2.6 and~7.4]{BvE18}, we use the
Thom class defined by the dual spinor bundles, with the
Bott generator on each fibre chosen in accordance with
its orientation.

Let $U_\xi\in\widetilde H^{2r}(\operatorname{Th}(\xi);\Z)$
be the ordinary integral Thom class, and let
$\Phi_{(U_\xi)_\Q}$ denote the corresponding rational
Thom isomorphism.
Writing $L_\xi$ for the determinant line bundle of $\xi$,
we have the Chern character formula
\cite[proof of Proposition~17]{BvE18}
\begin{equation}\label{eq:chern-character-thom}
    \Phi_{(U_\xi)_\Q}^{-1}(\ch(\tau_\xi))
    =e^{-c_1(L_\xi)/2}\Ahat(\xi)^{-1}.
\end{equation}

Recall from Section~\ref{subsec:B-operation} that
$\ch_j\in H^{2j}(KU;\Q)$ denotes the $j$-th stable Chern
character, and that we use the same notation for its
restriction to $ku$.
The following lemma expresses \eqref{eq:chern-character-thom}
in terms of these stable Chern characters.

\begin{lemma}\label{lem:stable-thom-character}
Let $V$ be the universal stable spin$^c$ bundle over
$B\Spinc$ with determinant class $c$.
Let $M\Spinc$ be its Thom spectrum, with ordinary integral
Thom class $U\in H^0(M\Spinc;\Z)$.
There exists a map of spectra
\[
    \mathcal U\colon M\Spinc\longrightarrow ku
\]
such that, for every $j\geq0$,
\[
    \Phi_{U_\Q}^{-1}(\mathcal U^*(\ch_j))
    =[e^{-c/2}\Ahat(V)^{-1}]_{2j},
\]
where
\[
    \Phi_{U_\Q}\colon H^*(B\Spinc;\Q)
    \xrightarrow{\cong}H^*(M\Spinc;\Q)
\]
is the rational Thom isomorphism.
In particular, $\mathcal U^*(\ch_0)=U_\Q$.
\end{lemma}

\begin{proof}
The $K$-theory Thom classes of spin$^c$ vector bundles
give rise to the Atiyah-Bott-Shapiro orientation
\cite[Chapter~VIII, Section~6]{BMMS86}
\[
    M\Spinc\longrightarrow KU.
\]
Since $M\Spinc$ is connective, the orientation factors
through the connective cover of $KU$ as
\[
    M\Spinc\xrightarrow{\mathcal U}ku\longrightarrow KU.
\]

Let $V_{2r}$ denote the universal spin$^c$ bundle of
rank $2r$ over $B\Spinc(2r)$, and let
$\tau_{2r}=\tau_{V_{2r}}$ be its $K$-theory Thom class.
Write
\[
    s_r\colon\Sigma^\infty\operatorname{Th}(V_{2r})
    \longrightarrow\Sigma^{2r}M\Spinc
\]
for the canonical map arising from the construction of
the Thom spectrum, and $\jmath\colon ku\to KU$ for the
connective cover map.
By construction of the Thom orientation and the
compatibility of the Chern character with Bott periodicity,
we have the commutative diagram
\[
\xymatrix@C=3em@R=3em{
    \Sigma^\infty\operatorname{Th}(V_{2r})
    \ar[r]^-{s_r}
    \ar[d]_{\tau_{2r}}
    & \Sigma^{2r}M\Spinc
    \ar[r]^-{\Sigma^{2r}\mathcal U}
    & \Sigma^{2r}ku
    \ar[d]_{\Sigma^{2r}\jmath}
    \ar@/^3pc/[dd]^{\Sigma^{2r}\ch_j}\\
    KU
    \ar[d]_{\ch_{r+j}}
    & &
    \Sigma^{2r}KU
    \ar[ll]^-{\cdot\beta^r}
    \ar[d]_{\Sigma^{2r}\ch_j}\\
    \Sigma^{2r+2j}H\Q
    \ar@{=}[rr]
    & &
    \Sigma^{2r+2j}H\Q,
}
\]
where $\cdot\beta^r$ denotes multiplication by the
$r$-th power of the Bott element $\beta\in\pi_2(KU)$.
Under the suspension isomorphism, the diagram implies 
\[
    s_r^*(\mathcal U^*(\ch_j))
    =[\ch(\tau_{2r})]_{2r+2j}
    \in\widetilde H^{2r+2j}(\operatorname{Th}(V_{2r});\Q).
\]
Passing to the stable Thom isomorphism in
\eqref{eq:chern-character-thom}, we obtain
\[
    \Phi_{U_\Q}^{-1}(\mathcal U^*(\ch_j))
    =[e^{-c/2}\Ahat(V)^{-1}]_{2j}.
\]
In particular, taking $j=0$ proves 
$\mathcal U^*(\ch_0)=\Phi_{U_\Q}(1)=U_\Q$.
\end{proof}

Combining the stable Thom class formula with the two
identities for the Adams-Chern characters in
Lemma~\ref{lem:stable-adams-characters}, we obtain the
following spin$^c$ extension of the Todd--Wu formula.

\begin{lemma}\label{lem:todd-wu-lift}
Let $V$ be the universal stable spin$^c$ bundle over
$B\Spinc$ with determinant class $c$.
There exists a class
$\mu^{\mathrm{Td}}\in H^{2n}(B\Spinc;\Z)$ satisfying
\[
    (\mu^{\mathrm{Td}})_\Q
    =T_n[e^{c/2}\Ahat(V)]_{2n},
    \qquad
    \rho_2(\mu^{\mathrm{Td}})=v_{2n}(V),
\]
where $v_{2n}(V)$ is the $2n$-th tangential Wu class.
\end{lemma}

\begin{proof}
Let $\mathcal U$ and $U$ be as in
Lemma~\ref{lem:stable-thom-character}, and write
$\bar U=\rho_2(U)$.
Let $\Phi_U$, $\Phi_{U_\Q}$ and $\Phi_{\bar U}$ denote
the Thom isomorphisms with integral, rational and mod-$2$
coefficients, respectively. 
Let $\iota\colon B\Spinc\to B\Spinc$ be the stable
inversion of Lemma~\ref{lem:stable-inversion}.
Define
\[
    \mu^{\mathrm{Td}}
    =(\iota^*\circ\Phi_U^{-1}\circ\mathcal U^*)
      (\mathrm{ac}_n)
    \in H^{2n}(B\Spinc;\Z),
\]
where $\mathrm{ac}_n\in H^{2n}(ku;\Z)$ is the stable Adams-Chern character of Lemma~\ref{lem:stable-adams-characters}.

Since Thom isomorphisms and induced maps in cohomology
commute with change of coefficients, it follows from
the first identity in \eqref{eq:stable-adams-characters}
and the stable Thom class formula in Lemma \ref{lem:stable-thom-character} that
\[
\begin{split}
    (\mu^{\mathrm{Td}})_\Q
    &=(\iota^*\circ\Phi_{U_\Q}^{-1}\circ\mathcal U^*)
      ((\mathrm{ac}_n)_\Q)\\
    &=T_n(\iota^*\circ\Phi_{U_\Q}^{-1}\circ\mathcal U^*)
      (\ch_n)\\
    &=T_n\iota^*\bigl([e^{-c/2}\Ahat(V)^{-1}]_{2n}\bigr)\\
    &=T_n[e^{c/2}\Ahat(V)]_{2n},
\end{split}
\]
where the last equality follows from the identities in Lemma \ref{lem:stable-inversion}. 

For the mod-$2$ reduction, we first identify
$\mathcal U^*(\mathrm{ac}_0)$ with the integral Thom
class $U$.
By \eqref{eq:stable-adams-characters} and
Lemma~\ref{lem:stable-thom-character}, we have
\[
    (\mathcal U^*(\mathrm{ac}_0))_\Q
    =\mathcal U^*(\ch_0)=U_\Q.
\]
Since the Thom isomorphism implies 
\[
    H^0(M\Spinc;\Z)\cong H^0(B\Spinc;\Z)\cong\Z,
\]
it follows that
\[
    \mathcal U^*(\mathrm{ac}_0)=U.
\]
Recall that $\chi$ denotes the canonical anti-automorphism
of the mod-$2$ Steenrod algebra.
The second identity in \eqref{eq:stable-adams-characters}
and the naturality of Steenrod operations now imply 
\[
\begin{split}
    \rho_2(\mathcal U^*(\mathrm{ac}_n))
    &=\mathcal U^*(\rho_2(\mathrm{ac}_n))\\
    &=\mathcal U^*\bigl(
        \chi(\Sq^{2n})(\rho_2(\mathrm{ac}_0))\bigr)\\
    &=\chi(\Sq^{2n})\bigl(
        \rho_2(\mathcal U^*(\mathrm{ac}_0))\bigr)\\
    &=\chi(\Sq^{2n})(\bar U).
\end{split}
\]

Recall that the normal Wu classes $\nu_i(V)$ are
defined by the formula~\cite[Appendix~E.1.1]{HS05}
\[
    \Phi_{\bar U}(\nu_i(V))=\chi(\Sq^i)(\bar U),
\]
and are related to the tangential Wu classes by
$\nu_i(V)=v_i(-V)$.
Thus, by the definition of $\mu^{\mathrm{Td}}$ and
the preceding identities, we obtain
\[
\begin{split}
    \rho_2(\mu^{\mathrm{Td}})
    &=\rho_2\bigl(
        (\iota^*\circ\Phi_U^{-1}\circ\mathcal U^*)
        (\mathrm{ac}_n)\bigr)\\
    &=(\iota^*\circ\Phi_{\bar U}^{-1})
      \bigl(\rho_2(\mathcal U^*(\mathrm{ac}_n))\bigr)\\
    &=(\iota^*\circ\Phi_{\bar U}^{-1})
      \bigl(\chi(\Sq^{2n})(\bar U)\bigr)\\
    &=\iota^*(\nu_{2n}(V))\\
    &=\iota^*(v_{2n}(-V))\\
    &=v_{2n}(V),
\end{split}
\]
where the last equality follows from the naturality
of Wu classes and the identity $\iota^*(V)=-V$
in Lemma~\ref{lem:stable-inversion}.
\end{proof}

\begin{remark}\label{rem:todd-wu}
Lemma~\ref{lem:todd-wu-lift} extends the classical
Todd--Wu formula of Atiyah and Hirzebruch to the
spin$^c$ setting.
For a complex vector bundle $\xi$, let
$\operatorname{Td}_n(\xi)$ denote the degree-$2n$
component of its Todd class.
Atiyah and Hirzebruch~\cite[Section~2.11, (18)]{AH61}
established the formula
\[
    v_{2n}(\xi_\R)\equiv 2^n\operatorname{Td}_n(\xi)\pmod 2,
\]
where the polynomial on the right has coefficients
with odd denominators and is reduced modulo $2$.
Since $T_n/2^n$ is odd, this formula is equivalent to
\[
    \rho_2(T_n\operatorname{Td}_n(\xi))=v_{2n}(\xi_\R).
\]

Let $\xi$ now be the universal stable complex vector
bundle over $BU$, and let $f\colon BU\to B\Spinc$ be
the map induced by the canonical spin$^c$ structure
on its underlying real bundle.
By Lemma~\ref{lem:todd-wu-lift} and the identity
$\operatorname{Td}(\xi)=e^{c_1(\xi)/2}\Ahat(\xi_\R)$,
we have
\[
    (f^*(\mu^{\mathrm{Td}}))_\Q
    =T_n[e^{c_1(\xi)/2}\Ahat(\xi_\R)]_{2n}
    =T_n\operatorname{Td}_n(\xi).
\]
Since $H^*(BU;\Z)$ is torsion-free and
$T_n\operatorname{Td}_n$ is an integral polynomial
in the Chern classes, it follows that
\[
    f^*(\mu^{\mathrm{Td}})=T_n\operatorname{Td}_n(\xi)
    \in H^{2n}(BU;\Z).
\]
Thus the classical Todd--Wu formula is recovered
by restricting Lemma~\ref{lem:todd-wu-lift} to $BU$.
\end{remark}

Having constructed the universal integral Wu lift
$\mu^{\mathrm{Td}}$, we now combine it with the quadratic
operation $B_n(-)$ to complete the proof of
Theorem~\ref{thm:variation}.

\begin{proof}[Proof of Theorem~\ref{thm:variation}]
Let $B_n$ be the natural quadratic operation constructed
in Section~\ref{subsec:B-operation}, and let
$\mu^{\mathrm{Td}}$ be a universal integral Wu lift as in
Lemma~\ref{lem:todd-wu-lift}.
By naturality, on every closed spin$^c$ $4n$-manifold $M$,
we have
\[
    (\mu^{\mathrm{Td}})_\Q
    =T_n[e^{c/2}\Ahat(TM)]_{2n},
    \qquad
    \rho_2(\mu^{\mathrm{Td}})=v_{2n}(TM).
\]
Substituting the first identity into
\eqref{eq:Bn-reference-index}, we obtain
\[
    \ind(D_M^c\otimes B_n(-x))=\frac12\langle x^2-\mu^{\mathrm{Td}}x,[M]\rangle=q_{\mu^{\mathrm{Td}}}(x).
\]

Now let $\mu\in H^{2n}(M;\Z)$ be any integral lift of
$v_{2n}(TM)$.
Since $\rho_2(\mu)=\rho_2(\mu^{\mathrm{Td}})$, it follows that $\mu=\mu^{\mathrm{Td}}+2a$ for some
$a\in H^{2n}(M;\Z)$.
By the definition of $q_\mu$, we have
\[
    q_\mu(x)=\frac12\langle
        x^2-(\mu^{\mathrm{Td}}+2a)x,[M]\rangle=q_{\mu^{\mathrm{Td}}}(x)-\langle ax,[M]\rangle.
\]
On the other hand, Corollary~\ref{cor:B-choice} implies 
the corresponding identity in $\widetilde K^0(M)$:
\[
    B_n(a-x)-B_n(a)=B_n(-x)-b_M(ax).
\]
Thus, by the index formula in Corollary \ref{cor:B-choice}, we obtain
\[
\begin{split}
    \ind\bigl(D_M^c\otimes[B_n(a-x)-B_n(a)]\bigr)
    &=\ind(D_M^c\otimes B_n(-x))
      -\ind(D_M^c\otimes b_M(ax))\\
    &=q_{\mu^{\mathrm{Td}}}(x)-\langle ax,[M]\rangle\\
    &=q_\mu(x),
\end{split}
\]
which proves the general index formula in the theorem.

Finally, since $\mu=\mu^{\mathrm{Td}}+2a$, we have
\[
    a_\Q=\frac12\bigl(\mu_\Q-(\mu^{\mathrm{Td}})_\Q\bigr)=\frac12\bigl(
        \mu_\Q-T_n[e^{c/2}\Ahat(TM)]_{2n}
      \bigr).
\]
Thus $a_\Q$ is independent of the choices of
$\mu^{\mathrm{Td}}$ and $a$.
By Corollary~\ref{cor:B-choice}, so is the twisting class
$B_n(a-x)-B_n(a)$ for a fixed operation $B_n$.
\end{proof}

Combining Theorems~\ref{thm:main} and~\ref{thm:variation},
we obtain an index formula for the modified signature
associated with an arbitrary integral Wu lift.

\begin{corollary}\label{cor:arbitrary-lift-index}
Let $M$ be a closed spin$^c$ $4n$-manifold with determinant
line bundle $L$, and let $\mu=\mu^{\mathrm{Td}}+2a$ be any
integral lift of $v_{2n}(TM)$, where $a\in H^{2n}(M;\Z)$.
Let $\Theta_n^{\mathrm{Td}}(TM,L)$ be a twisting class
provided by Theorem~\ref{thm:main} for the universal
lift $\mu^{\mathrm{Td}}$. Then
\[
    \frac{\sigma_\mu(M)}8
    =\ind\bigl(D_M^c\otimes[\Theta_n^{\mathrm{Td}}(TM,L)-B_n(a)]\bigr).
\]
\end{corollary}

\begin{proof}
Applying Theorem~\ref{thm:variation} with $x=-a$, we obtain
\[
    \ind(D_M^c\otimes B_n(a))
    =q_{\mu^{\mathrm{Td}}}(-a)
    =\frac{\sigma_{\mu^{\mathrm{Td}}}(M)-\sigma_\mu(M)}8.
\]
On the other hand, by Theorem~\ref{thm:main},
\[
    \frac{\sigma_{\mu^{\mathrm{Td}}}(M)}8
    =\ind(D_M^c\otimes\Theta_n^{\mathrm{Td}}(TM,L)).
\]
Subtracting the two identities proves the desired formula.
\end{proof}

\appendix
\section{Low-dimensional models of the variation}
\label{subsec:variation-examples}

In this appendix, we provide geometric realizations of the
operations $B_1$ and $B_2$ in Theorem~\ref{thm:variation}.
Recall that $T_1=2$ and $T_2=12$.
By Lemma~\ref{lem:todd-wu-lift}, the universal Wu lifts
in degrees $2$ and $4$ are given in rational cohomology by
\[
    \mu_2^{\mathrm{Td}}=c,\qquad
    \mu_4^{\mathrm{Td}}=\frac{3c^2-p_1}{2}.
\]

\subsection{The line bundle model in dimension $4$}

Let $Y$ be a finite CW complex of dimension at most $5$.
For $z\in H^2(Y;\Z)$, let $L_z$ be the complex line
bundle with $c_1(L_z)=z$. We have
\[
    \ch(L_z-1)=e^z-1=z+\frac{z^2}{2}.
\]
Since $T_1=2$, we may take $B_1=L_u-1$ on the
$5$-skeleton $X_1$ of $K(\Z,2)$ in
Lemma~\ref{lem:B-universal}, and hence
$B_1(z)=L_z-1$.

Let $M$ be a closed spin$^c$ $4$-manifold and write
$\mu=c+2a$ for an arbitrary integral Wu lift.
The twisting class in Theorem~\ref{thm:variation} is
\[
    B_1(a-x)-B_1(a)=L_{a-x}-L_a.
\]
Thus
\[
    q_\mu(x)=\ind(D_M^c\otimes L_{a-x})-\ind(D_M^c\otimes L_a).
\]
Taking $a=0$ recovers the index difference arising from
the line bundle coupling of Hopkins and Singer
\cite[p.~332]{HS05}.

\subsection{The \texorpdfstring{$E_6$}{E6} model in dimension $8$}

In dimension $8$, we realize $B_2$ using a $27$-dimensional
irreducible complex representation of $E_6$.
This construction is motivated by the use of $E_7$-bundles
for quadratic refinements in the spin case and the discussion
of its spin$^c$ analogue in~\cite[Section~4.4]{HTY22}.
Related constructions using $E_8$-bundles for cubic forms
in dimension $12$ can be found in~\cite{FH21,HHLZ22}.

Let $E_6$ denote the compact simply connected exceptional
Lie group. Recall that
\[
    \pi_3(E_6)\cong\Z,\qquad
    \pi_i(E_6)=0\quad\text{for }1\leq i\leq8,\ i\neq3
\]
\cite[Section~1]{Ka68}.
By the Hurewicz theorem, a generator
$\zeta\in H^4(BE_6;\Z)\cong\Z$ defines a map
\[
    \zeta\colon BE_6\longrightarrow K(\Z,4)
\]
inducing isomorphisms on homotopy groups through degree $9$.
In particular, its homotopy fibre is $8$-connected.

We specify the sign of $\zeta$ by computing the Chern
character of the universal associated vector bundle.
Our calculation uses restriction to $SU(2)$, as in the
computation for the adjoint $E_8$-bundle in
\cite[proof of Proposition~4.7]{FH21}.

\begin{lemma}\label{lem:E6-character}
Let $\mathcal W$ be the universal complex vector bundle
over $BE_6$ associated with either of the two
$27$-dimensional irreducible complex representations of $E_6$.
The generator $\zeta\in H^4(BE_6;\Z)$ can be chosen so that,
through degree $8$,
\[
    \ch(\mathcal W)=27+6\zeta+\frac{\zeta^2}{2}.
\]
\end{lemma}

\begin{proof}
Consider the root subgroup $\jmath\colon SU(2)\hookrightarrow E_6$
corresponding to the $SU(2)$ factor of the maximal rank
subgroup with Lie algebra $\mathfrak{su}(2)\oplus\mathfrak{su}(6)$.
The restriction of either $27$-dimensional irreducible
complex representation decomposes as
\[
    \mathbf{27}|_{SU(2)}
    \cong\mathbf{2}^{\oplus6}\oplus\mathbf{1}^{\oplus15}
\]
\cite[Appendix~C, (C.2)]{AS07}, where $\mathbf{2}$ is the
standard $2$-dimensional complex representation of $SU(2)$
and $\mathbf{1}$ is the trivial $1$-dimensional representation.
By Bott's theorem~\cite[Remark~B.8(c)]{NW09} and the
Hurewicz theorem, we have an isomorphism
\[
    (B\jmath)^*\colon H^4(BE_6;\Z)
    \xrightarrow{\cong}H^4(BSU(2);\Z).
\]
Let $S$ be the universal complex rank-$2$ bundle over
$BSU(2)$ with formal Chern roots $\pm t$.
We choose $\zeta$ so that $(B\jmath)^*(\zeta)=-c_2(S)=t^2$.

By the preceding homotopy calculation, the rational
cohomology of $BE_6$ through degree $8$ has basis
$1,\zeta,\zeta^2$.
Thus, through degree $8$, we may write
\[
    \ch(\mathcal W)=27+a\zeta+b\zeta^2,\qquad a,b\in\Q.
\]
Since $(B\jmath)^*(\mathcal W)\cong S^{\oplus6}\oplus
\underline{\C}^{15}$, restricting the Chern character to 
$BSU(2)$ and comparing terms through degree $8$, we obtain
\[
    27+at^2+bt^4=6(e^t+e^{-t})+15
    =27+6t^2+\frac{t^4}{2}.
\]
Hence $a=6$ and $b=1/2$.
\end{proof}

We now use $\mathcal W$ to construct the universal
$K$-theory class $B_2$.
Recall from Section~\ref{subsec:B-operation} that
$X_2=K(\Z,4)^{(9)}$ and $u\in H^4(X_2;\Z)$ is the
restriction of the fundamental class of $K(\Z,4)$.
Since the homotopy fibre of $\zeta$ is $8$-connected,
by obstruction theory the inclusion $X_2\hookrightarrow K(\Z,4)$
admits a homotopy lift $f_2$:
\[
\xymatrix{
    & BE_6\ar[d]^{\zeta}\\
    X_2\ar@{^{(}->}[r]\ar@{-->}[ur]^{f_2}
    & K(\Z,4).
}
\]
In particular, $f_2^*(\zeta)=u$.
By Lemma~\ref{lem:E6-character} and the fact that
$\dim X_2\leq9$, we have
\[
    \ch(f_2^*(\mathcal W)-27)
    =6u+\frac{u^2}{2}=\frac{T_2u+u^2}{2}.
\]
We may therefore take
$B_2=f_2^*(\mathcal W)-27\in\widetilde K^0(X_2)$
in Lemma~\ref{lem:B-universal}.

To describe the resulting operation $B_2$ on a finite
CW complex $Y$ of dimension at most $8$, we use the
natural bijection
\[
    [Y,BE_6]\xrightarrow{\cong}H^4(Y;\Z),
    \qquad [f]\longmapsto f^*(\zeta),
\]
which follows from obstruction theory since the homotopy
fibre of $\zeta$ is $8$-connected.
For $z\in H^4(Y;\Z)$, let $f_z\colon Y\to BE_6$ be
a map with $f_z^*(\zeta)=z$, and write
$W(z)=f_z^*(\mathcal W)$ for the associated rank-$27$
complex vector bundle.

Choose a map $g\colon Y\to X_2$ with $g^*(u)=z$.
Since $(f_2\circ g)^*(\zeta)=z$, we have
$f_z\simeq f_2\circ g$ by the above bijection.
It follows that
\[
    B_2(z)=g^*(B_2)=(f_2\circ g)^*(\mathcal W)-27=W(z)-27.
\]

We thus obtain the following index formulas in terms
of vector bundles associated with principal $E_6$-bundles.

\begin{proposition}\label{prop:E6-index}
Let $M$ be a closed spin$^c$ $8$-manifold and let
$\mu=\mu^{\mathrm{Td}}+2a$ be an integral lift of the
tangential Wu class $v_4(TM)$, where $a\in H^4(M;\Z)$.
With $W(z)$ as constructed above for $z\in H^4(M;\Z)$,
we have
\[
    q_\mu(x)=\ind(D_M^c\otimes W(a-x))-\ind(D_M^c\otimes W(a)),
    \qquad x\in H^4(M;\Z).
\]
In particular,
\[
    q_{\mu^{\mathrm{Td}}}(x)
    =\ind(D_M^c\otimes W(-x))-27\ind(D_M^c).
\]
\end{proposition}

\begin{proof}
With the above choice of $B_2$, the twisting class
in Theorem~\ref{thm:variation} is
\[
    B_2(a-x)-B_2(a)=W(a-x)-W(a).
\]
The first formula follows from Theorem~\ref{thm:variation},
and the second follows by taking $a=0$.
\end{proof}

\end{document}